\documentclass[oneside,11pt,reqno]{amsart}

\usepackage[utf8]{inputenc}
\usepackage{stmaryrd}
\usepackage{comment}
\usepackage{bbm}
\usepackage{mathrsfs}
\usepackage{enumerate}
\usepackage{latexsym,amsxtra}
\usepackage{dsfont}
\usepackage{slashed}
\usepackage[all]{xy}
\usepackage{amscd,graphics}
\usepackage{amsmath,amsfonts,amsthm,amssymb}
\usepackage{graphicx}
\usepackage{psfrag}
\usepackage{tikz-cd}
\usepackage{mathabx}
\usepackage{array}
\usepackage{longtable}
\usepackage{booktabs}

\newcolumntype{L}[1]{%
  >{\raggedright\arraybackslash}p{#1}%
}
\usepackage[hidelinks]{hyperref}
\usepackage[backend=biber,style=numeric]{biblatex}
\numberwithin{equation}{section}

\newtheorem{thm}{Theorem}[section]
\newtheorem{introthm}{Theorem}
\newtheorem{introcor}[introthm]{Corollary}

\newtheorem{assum}[thm]{Assumption}

\newtheorem{lem}[thm]{Lemma}
\newtheorem{cor}[thm]{Corollary}
\newtheorem{pro}[thm]{Proposition}

\theoremstyle{definition}
\newtheorem{defi}[thm]{Definition}

\theoremstyle{remark}

\newtheorem{ques}[thm]{Question}

\newcommand{\spinc}{\textnormal{spin}^{c}}

\newcommand{\FSW}{\textnormal{FSW}}

\newcommand{\Diff}{\textnormal{Diff}}
\newcommand{\Symp}{\textnormal{Symp}}
\newcommand{\Conf}{\textnormal{Conf}}

\newcommand{\Ker}{\textnormal{Ker}}

\newcommand{\Image}{\textnormal{Im}}

\newcommand{\KS}{\textnormal{KS}}
\newcommand{\Fr}{\textnormal{Fr}}
\newcommand{\SO}{\textnormal{SO}}

\newcommand{\U}{\textnormal{U}}

\newcommand{\Map}{\textnormal{Map}}

\newcommand{\T}{\textnormal{T}}

\newcommand{\PD}{\textnormal{PD}}

\newcommand{\Cont}{\textnormal{Cont}}

\makeatletter
\def\ps@firstpage{
 \def\@oddhead{}
 \def\@evenhead{}
 \def\@oddfoot{\hfil\thepage\hfil}
 \let\@evenfoot\@oddfoot}
\def\ps@headings{
 \def\@oddhead{}
 \def\@evenhead{}
 \def\@oddfoot{\hfil\thepage\hfil}
 \let\@evenfoot\@oddfoot}
\def\ps@plain{
 \def\@oddhead{}
 \def\@evenhead{}
 \def\@oddfoot{\hfil\thepage\hfil}
 \let\@evenfoot\@oddfoot}
\makeatother

\title{Family Seiberg--Witten invariant and Symplectic mapping class group on $4$-manifolds with concave boundaries}
\author{Yi Du}
\date{December 2026}

\begin{document}
\begin{abstract}
Let $(M,\omega)$ be a closed symplectic $4$-manifold and let $C\subset M$ be a symplectic sphere of self-intersection $-2$.
We study the boundary Dehn twists on the complement of a tubular neighborhood of $C$ in $(M,\omega)$. Using family Seiberg--Witten theory, we get a wide variety of symplectic $4$-manifolds with concave boundaries  such that the boundary Dehn twist has infinite order in the relative symplectic mapping class group but finite order in the relative smooth mapping class group. 
\end{abstract}
\maketitle

\section{Introduction}\label{sec: intro}
Let $(W,\omega_W)$ be a symplectic manifold with contact boundary
$(Y,\xi)$, and let $\alpha$ be a contact form defining $\xi$.
Denote by $\Symp(W,\omega_W;Y)$ the group of symplectomorphisms of
$(W,\omega_W)$ that agree with the identity near $Y$. We set $\pi_0\Symp(W,\omega_W;Y)$ to be the relative symplectic
mapping class group. When the Reeb flow of $\alpha$ generates an
$S^1$-action, the construction of Biran and Giroux defines a fibered
Dehn twist along $Y$~\cite{ChiangDingKoert12}. We call it the \emph{boundary Dehn twist} and denote it by $\tau_Y$.
A familiar four-dimensional example is the standard cotangent disk bundle
$DT^*S^2$. Its boundary Dehn twist is symplectically isotopic to the squared Lagrangian Dehn twist about the zero section and has infinite order in the relative symplectic mapping class group \cite{Seidel1997,Seidel2003,Uljarevic2014}. For the projective twist on $DT^*\mathbb{RP}^2$, see
\cite{Evans2011,ArabadjiBaykur2025}. A different local model arises on a disk bundle of degree $-1$ over $T^2$~\cite{DuLi2026II}. 

For manifolds with convex boundary, symplectic homology has been used
to study fibered Dehn twists~\cite{ChiangDingKoert12,Uljarevic2014}. Floer-theoretic methods have also been applied to boundary Dehn twists
of strong symplectic fillings~\cite{Drobnjak2026,WehrheimWoodward2016}. Recent work also uses mirror symmetry to study
compactly supported symplectomorphisms of certain Weinstein
manifolds~\cite{SmithWemyss2020,HackingKeating2021}.

Let $\Diff(W;Y)$ be the group of diffeomorphisms of $W$ that agree
with the identity near $Y$, and let
$i:\Symp(W,\omega_W;Y)\hookrightarrow\Diff(W;Y)$ be the inclusion.
For certain symplectic fillings, family Seiberg--Witten theory and
its refinements show that boundary Dehn twists have nontrivial images
in $\pi_0\Diff(W;Y)$ under $i_*$
\cite{KonnoLinMukherjeeMunoz-Echaniz2024,KonnoLinMukherjeeMunoz-Echaniz2024II,Miyazawa2024}.
In the smooth category, the underlying diffeomorphism is a special
case of a more general construction in which a loop in $\Diff(Y)$
based at the identity determines a ''generalized Dehn twist'' along $Y$. Such mapping classes have been studied along $3$-spheres
\cite{KronheimerMrowka2021,Lin2023,KrannichKupers2025}
and along other Seifert fibered $3$-manifolds
\cite{KonnoMallickTaniguchi2023,KangParkTaniguchi2024,Konno2026Exotic}.

Let $M$ be a closed symplectic $4$-manifold with a symplectic $(-2)$-sphere $C\subset M$. Removing the interior of a tubular neighborhood of $C$ will produce a manifold with concave boundary. We study the relative
symplectic mapping class of the boundary Dehn twist.
\begin{assum}\label{assum: assumption for closed manifolds}
$(M,\omega)$ is a closed symplectic $4$-manifold
with $b^+(M)>1$ and $\chi(M)\ne 0$.
There exists $a\in H^2(M;\mathbb Z)$
such that the cup-product map
\[
a\cup -:H^1(M;\mathbb Z)
\longrightarrow H^3(M;\mathbb Z)
\]
is injective.
\end{assum}
\begin{assum}\label{assum: assumption for symp surface} 
There is an embedded symplectic
sphere $C\subset M$ of self-intersection $-2$ satisfying
\begin{equation}\label{equa: area condition for curve}
\langle[\omega],[C]\rangle
\ge \langle[\omega],K_\omega\rangle,
\end{equation}  
where $K_\omega$ is the canonical class of $\omega$.
\end{assum}

Choose a closed standard tubular neighborhood $V_C$ of $C$, set
$W=M\setminus\operatorname{Int}(V_C)$ and $\omega_W=\omega|_W$.
The concave boundary $Y=\partial W$ is the normal circle bundle of $C$. Rotation of its fibers gives the Reeb circle action defining the
boundary twist $\tau_Y$ on $W$, as in
Section~\ref{subsubsec: fibered Dehn twist along symp surface}.
Since $Y\cong\mathbb{RP}^3$, the loop that rotates each fiber through two full turns is null-homotopic in $\Diff(Y)$. Thus $\tau_Y^2$ is smoothly
isotopic to the identity relative to the boundary
(Lemma~\ref{lem: smooth trivial Dehn twist for -2 sphere}). We set $K(W,\omega_W;Y)$ to be 
\begin{equation}\label{equa: definition of K group}
\Ker\bigl(i_*:\pi_0\Symp(W,\omega_W;Y)\rightarrow \pi_0\Diff(W;Y)\bigr).
\end{equation}
\begin{introthm}\label{introthm: symp mapping class and large curve}
Under Assumptions~\ref{assum: assumption for closed manifolds}
and~\ref{assum: assumption for symp surface}, the class $[\tau_Y^2]$ is of infinite order in $K(W,\omega_W;Y)$.
\end{introthm}
The same circle action on $Y$ defines a boundary twist $\tau_C$ on
$V_C$, which is symplectically isotopic to the identity relative to
the boundary. Suppose that $\tau_Y^n$ is symplectically isotopic to
the identity in $\Symp(W,\omega_W;Y)$. Then together with a chosen relative symplectic isotopy from the identity to $\tau_C^n$ on $V_C$,
such an isotopy in $\Symp(W,\omega_W;Y)$ defines a loop $f$ in $\Symp(M,\omega)$. Using the technique of generalized negative inflation and excision property of family Seiberg--Witten theory, we reduce the computation of the family Seiberg--Witten invariant $\FSW_{\mathrm{PD}[C]}([f])$ to a local calculation on $V_C$. For our choice of isotopy on $V_C$, this calculation
gives $\pm n$. If the Assumptions \ref{assum: assumption for closed manifolds} and \ref{assum: assumption for symp surface} are satisfied, then the charge conjugation forces the family Seiberg--Witten invariant over the $S^2$ bundle to
vanish, thus $n=0$.

Combining Theorem~\ref{introthm: symp mapping class and large curve} with the construction of symplectic spheres of large area in Section~\ref{subsec: large symp curves from E(1)}, we can obtain the following corollary.
\begin{introcor}\label{introthm: E(1) decomposition and rational fibered Dehn twist}
Suppose that $(M,\omega)$ is a closed symplectic $4$-manifold satisfying Assumption~\ref{assum: assumption for closed manifolds} and admitting a decomposition
$$(M,\omega)=(E(1),\eta)\#_{F=T}(M_1,\Omega_1),$$ 
where $F\subset E(1)$ is a regular elliptic fiber and $T\subset(M_1,\Omega_1)$ is an embedded symplectic torus of self-intersection $0$. Then there is a symplectic form $\omega'$ on $M$ and a symplectic
submanifold $W\subset(M,\omega')$ with concave boundary such that
$K(W,\omega'|_W;\partial W)$ is infinite.
\end{introcor}
Applying the generalized negative inflation in \cite{LiUsher2006} to $(M,\omega;C)$, there is a symplectic form $\eta$ on $M$ and a Lagrangian sphere $L\subset (M,\eta)$ such that $[L]=[C]$. 
\begin{ques}\label{ques: squared SD twist on closed manifolds}
Let $\tau_L$ denote the Lagrangian Dehn twist along $L$, and set $K(M,\eta):=\Ker(\pi_0\Symp(M,\eta)\to\pi_0\Diff(M))$. Does $[\tau_L^2]$ have infinite order in $K(M,\eta)$?
\end{ques}

\textbf{AI use disclosure}. The author used ChatGPT tools to identify a gap in an earlier argument
for proposed examples addressing
Question~\ref{ques: squared SD twist on closed manifolds}. ChatGPT has been used in literature searches and proofreading. In particular, ChatGPT 5.6 Sol is used in the proof of Lemma \ref{lem: large rational surface in E(1)}.

The author checks and rewrites all the content generated by AI and takes full responsibility for the mathematical arguments
and results.

\textbf{Acknowledgement}. Lemma~\ref{lem: extension of spinc structure-Delta_f evalulation} generalizes a result communicated to the author by Gleb Smirnov. The author is grateful to Tian-Jun Li for suggesting the study of symplectic mapping classes on manifolds with boundary. The author also thanks Jianfeng Lin, Juan Mu{\~n}oz-Ech{\'a}niz and Weiwei Wu for helpful discussions.

\section{Fibered Dehn twist and symplectic isotopies}\label{sec: fibered Dehn twists}
In this section, we study fibered Dehn twists $\tau_P$ in symplectic $4$-manifolds and relate isotopies from $\tau_P$ to $id$ in \textit{relative} symplectomorphism groups to loops in the corresponding \textit{absolute} symplectomorphism groups. In particular, we study fibered Dehn twists along $\mathbb{RP}^3$ in the rational ruled surface in Section \ref{subsec: local calculation for hirzebruch surface}.

From now on, the diffeomorphism and symplectomorphism groups carry the $C^\infty$ topology.
We use smooth representatives when working with homotopy classes in the diffeomorphism/Symplectomorphism groups. 
Unless an explicit parametrization is prescribed, chosen isotopies are
constant near their time endpoints.
\subsection{Fibered Dehn twist along regular contact $3$-manifolds}
Let $(M,\omega)$ be a symplectic $4$-manifold with a regular
contact-type hypersurface $P$. 

Let $\lambda$ be a primitive of $\omega$ near $P$ chosen so that $\alpha=\lambda|_P$ is a contact form whose Reeb flow $\varrho_u$ has common minimal period $T>0$. Use the normalized action
$\rho_\vartheta=\varrho_{T\vartheta/(2\pi)}$, $\vartheta\in\mathbb R/2\pi\mathbb Z$.
Identify a collar of $P\subset M$ with $P\times[0,1]$ so that
$P \cong P\times\{0\}$ and $\omega=d(a(t)\alpha)$ for a positive function $a$. The action $\rho_\vartheta$ acts on the $P$-factor. Let $f : [0,1] \to \mathbb{R}$ be a smooth function such that $f$ equals $2\pi$ near $t = 0$ and $0$ near $t = 1$. 
\begin{defi}\label{defi: fibered Dehn twist}
For each integer $n$, the $n$-th power of the fibered Dehn twist along $P$ is the symplectomorphism
\[
\tau_P^n : P \times [0,1] \longrightarrow P \times [0,1],\quad(y,t)\rightarrow\bigl(\rho_{nf(t)}(y),t\bigr).
\]
It can be extended to a symplectomorphism on $(M,\omega)$ by the identity outside the collar, and we still denote it by $\tau_P^n$. In particular,
$\tau_P^0=id$ and $\tau_P^{-n}=(\tau_P^n)^{-1}$.

\end{defi}

We use $s\in[0,1]$ for parameters of an isotopy, and $s\in\mathbb R/\mathbb Z$ for a based loop. For every $n\in\mathbb Z$, the is a canonical isotopy given by
\begin{equation}\label{equa: canonical isotopy}
I_s^{(n)}(y,t):=\bigl(\rho_{nsf(t)}(y),t\bigr),
\qquad (y,s)\in P\times [0,1]
\end{equation}
and extended by the identity across $P\times \{1\}$. It satisfies $I_0^{(n)}=id$ and $I_1^{(n)}=\tau_P^n$.
On a smaller collar $P\times[0,\varepsilon]$ of $P$, $I^{(n)}$ has the prescribed expression
\[
I_s^{(n)}(y,t)=\bigl(\rho_{2\pi ns}(y),t\bigr).
\]
\begin{defi}
We define $$\gamma^{(n)}:\mathbb{R}/\mathbb{Z}\rightarrow \Cont(P,\alpha),\quad s\rightarrow \rho_{2\pi ns},$$ 
where $\Cont(P,\alpha)$ is the strict contactomorphism group of $(P,\alpha)$.
\end{defi}

Now suppose that $(Y,\alpha)$ is a closed connected regular contact
$3$-manifold, and let $\mathcal R$ denote its Reeb vector field. By [Theorem $1.1$, \cite{GrabowskaGrabowski2025}], $\mathcal{R}$ induces a principal $S^1$ bundle
\[
\pi:Y\longrightarrow B:=Y/S^1,
\]
and there is a unique symplectic form $\sigma$ on $B$ such that $d\alpha=\pi^*\sigma$. Thus $(Y,\alpha)\to(B,\sigma)$ is a Boothby--Wang bundle
\cite{BoothbyWang,Geiges}.
\begin{lem}
\label{lem:vertical-contactomorphisms}
Let $\xi=\ker\alpha$ be the contact structure defined by $\alpha$ and define
\begin{equation}\label{equa: standard contactomorphisms}
\Cont(Y,\xi,\alpha;\pi)
:=
\bigl\{
\phi\in\Cont(Y,\alpha):
\pi\circ\phi=\pi
\bigr\}.
\end{equation}
Let $\rho_\vartheta$ be the normalized Reeb circle action. Then
\[
\rho:\mathbb R/2\pi\mathbb Z\longrightarrow
\operatorname{Cont}(Y,\xi,\alpha;\pi),\quad
\vartheta\longmapsto\rho_\vartheta
\]
is an isomorphism between topological groups.
\end{lem}
\begin{proof}
Let $\phi\in\Cont(Y,\xi,\alpha;\pi)$. Since $\phi^*\alpha=\alpha$,
$\phi$ preserves the Reeb vector field $\mathcal{R}$ and $\phi\circ \rho_t=\rho_t\circ \phi$. Since $\pi\circ\phi=\pi$, the map $\phi$ is a gauge
transformation of the principal $S^1$-bundle $\pi:Y\to B$. Thus
there is a unique smooth map
$u:B\rightarrow S^1$ such that
\[
\phi(y)=\rho_{u(\pi(y))}(y).
\]
Let $T>0$ be the common minimal Reeb period of $\alpha$.
If $d\vartheta$ denotes the invariant one-form on
$S^1=\mathbb R/2\pi\mathbb Z$ normalized by $\int_{S^1}d\vartheta=2\pi$, then
\[
\phi^*\alpha=\alpha+\frac{T}{2\pi}\pi^*(u^*d\vartheta).
\]
Since $\phi^*\alpha=\alpha$, we have $u^*d\vartheta=0$. Hence $u$ is locally constant, and therefore constant since $B$ is
connected. Thus $\phi=\rho_\vartheta$ for a unique $\vartheta\in S^1$.

The map $\vartheta\mapsto\rho_\vartheta$ is continuous in the $C^\infty$ topology,
and its inverse is continuous by evaluation at any fixed point of
$Y$. Hence it is an isomorphism of topological groups.
\end{proof}

Suppose that $Y=\partial W$, with
the fixed collar and circle action above. We define the following based loops in
$\Cont(Y,\xi,\alpha;\pi)$:
\begin{equation}\label{equa: gamma_tau}
\gamma_{\tau_Y}(t):=\rho_{2\pi t},\qquad
\gamma_{\tau_Y}^{(n)}(t):=\rho_{2\pi nt},
\quad t\in\mathbb R/\mathbb Z.
\end{equation}
\begin{lem}\label{lem: common collar for relative isotopies}
Every continuous path $\{H_t|t\in[0,1]\}$ in $G:=\Symp(W,\omega_W;Y)$ is homotopic,
relative to its endpoints, to a smooth path fixing a common collar of $Y$ pointwise. 
\end{lem}
\begin{proof}
We attach a short outward contact collar to $(W,\omega_W)$ to get $(W^+,\omega^+)$, and extend each element of $G$ by the identity. Let
$\mathcal V$ be a convex neighborhood of zero in the space of closed one-forms on $W^+$ vanishing outside $W$ and near $Y$. By [Section~2.2, \cite{Banyaga2010}],
there is a local chart $\mathcal W:\mathcal U\to\mathcal V$ near the identity in $G$,
with $\mathcal W(\mathrm{id})=0$. Under the Weinstein chart, the fixed points of $g\in G$ correspond to the zeros of $\mathcal W(g)$; thus $g$ fixes a given collar
pointwise if and only if $\mathcal W(g)$ vanishes there.

By the compactness of $[0,1]$, we can take a subdivision $0=t_0<t_1<\cdots<t_N=1$ such that
$H_{t_i}^{-1}\circ H_t\in\mathcal U$ whenever
$t\in[t_i,t_{i+1}]$, and set $\alpha_i(t)=\mathcal W(H_{t_i}^{-1}\circ H_t)$.\\
The finitely many maps $H_{t_0},\ldots,H_{t_N}$ fix a common collar
$C_\epsilon\cong[0,\epsilon]\times Y$ pointwise, hence
$\alpha_i(t_{i}),\alpha_i(t_{i+1})$ vanish on $C_\epsilon$ for every $i$. Choose a smooth function $\lambda_i:[t_i,t_{i+1}]\to[0,1]$ equal to $0$ near $t_i$
and to $1$ near $t_{i+1}$, and define
\[
\widetilde H_t
=H_{t_i}\circ\mathcal W^{-1}
\bigl(\lambda_i(t)\alpha_i(t_{i+1})\bigr),
\qquad t\in[t_i,t_{i+1}].
\]
Each segment $\tilde H_t$ fixes $C_\epsilon$ pointwise, joins $H_{t_i}$ to
$H_{t_{i+1}}$, and is constant near its endpoints. Thus they form a smooth path with the required common collar.

To obtain the homotopy between $\tilde H$ and $H$, we just need to find a homotopy for each segment. Set
\[
\alpha_{i,u}(t)
=(1-u)\alpha_i(t)
+u\lambda_i(t)\alpha_i(t_{i+1}),
\qquad 0\leq u\leq1,
\]
then $H_{t_i}\circ\mathcal W^{-1}(\alpha_{i,u})$ is the desired homotopy from $H$ to $\tilde H$ in the segment $[t_i,t_{i+1}]$.
\end{proof}
Set
\[
\Symp(W,\omega_W;\pi)
:=\{g\in\Symp(W,\omega_W)\mid g|_Y\in\Cont(Y,\xi,\alpha;\pi)\}.
\]
\begin{lem}\label{lem: isotopy to loops of symplectomorphisms}
Fix an integer $n$, and let $H_t$ be a symplectic
isotopy from $id$ to $\tau_Y^n$ relative to a fixed collar $Y\times [0,\epsilon]$
of $Y$. Shrink $\epsilon$ so that $f\equiv2\pi$ on $[0,\epsilon]$. After reparametrizing $H_t$ to be constant near $t=0,1$, the path
\[
L_t:=H_t^{-1}\circ I_t^{(n)},\qquad t\in[0,1],
\]
defines a smooth based loop in $\Symp(W,\omega_W;\pi)$ satisfying
\[
L_t(y,s)=(\rho_{2\pi nt}(y),s)
\]
on the fixed collar. Conversely, every based smooth loop $\{L_t|t\in S^1\}$ in $\Symp(W,\omega_W;\pi)$ determines an isotopy
from $id$ to $\tau_Y^n$ in $\Symp(W,\omega_W;Y)$ provided that on a fixed collar $Y \times [0,\epsilon]$,  
\[
L_t(y,s)=(\rho_{2\pi nt}(y),s), \quad t\in S^1.
\]
\end{lem}
\begin{proof}
Since $H_0=id$ and $H_1=\tau_Y^n=I_1^{(n)}$, we have $L_0=L_1=id$. Extend $I_t^{(n)}$ to real $t$ by the same formula. For small $u>0$, $L_u=I_u^{(n)}$ and $L_{1-u}=(I_1^{(n)})^{-1}I_{1-u}^{(n)}=I_{-u}^{(n)}$, so $L_t$ is smooth near $[0]\in\mathbb R/\mathbb Z$. On the collar $H_t=id$,
so $L_t=I_t^{(n)}$ there.  

Conversely, $L_t=I_t^{(n)}$ on $Y \times [0,\epsilon]$, and $L_t^{-1}=I_t^{(-n)}$ there for each $t$. Thus $H_t:= I^{(n)}_t\circ L_t^{-1}$ is an isotopy from $ I^{(n)}_0\circ L_0^{-1}=id$ to $I^{(n)}_1\circ L_1^{-1}=\tau_Y^n$, relative to the collar. Moreover, $H_t^{-1}\circ I_t^{(n)}=L_t$.
\end{proof}

\subsubsection{Fibered Dehn twist and symplectic surfaces}\label{subsubsec: fibered Dehn twist along symp surface}
Let $(M,\omega)$ be a symplectic $4$-manifold and let $C\subset int(M)$ be a closed symplectic surface with $m=C^2\ne0$ and $\langle\omega,[C]\rangle=1$. Set $\sigma=\omega|_C$, and let $\beta$ be a connection $1$-form on the normal circle bundle such that $d\beta=-2\pi m\pi^*\sigma$. In a small tubular neighborhood $V_C$ of $C$, a point can be written as $(x,r,\vartheta)$, and  $\omega$ can be written as
\begin{equation}\label{eq: standard neighborhood positive section}
\omega|_{V_C}=\pi^*\sigma+d(r^2\beta),
\end{equation}
where $r\in[0,R]$ is the radial coordinate. On $V_C\setminus C$, 
$\lambda:=(r^2-1/(2\pi m))\beta$ satisfies $d\lambda=\omega$.
Let $P_c=\{r=c\}$, $Y=P_R$, and $k=R^2-1/(2\pi m)\ne0$.
Then $\alpha_Y=\lambda|_Y=k\beta|_Y$ is a contact form,
with $R_{\alpha_Y}=k^{-1}\partial_\vartheta$ and Reeb period
$T_Y=2\pi|k|$. In this paper, we focus on the case that $m<0$, which implies that $k>0$.

\begin{defi}\label{defi: local elliptic twist}
We define $\tau_{C}$ to be the fibered Dehn twist along $Y$. We suppose that $\tau_C$ is supported in $\underset{r\in[\epsilon_1,\epsilon_2]}{\bigcup}P_r$ for some positive numbers $\epsilon_1<\epsilon_2< R$, and we can extend it to a symplectomorphism on $(M,\omega)$ by the identity. We still denote the extension by $\tau_C$, it is the fibered Dehn twist along $Y$
with the opposite sign to $\tau_Y$ on $W$.
\end{defi}
In this case, the normalized Reeb circle action is
\begin{equation}\label{equa: circle action on partial N(C)}
\rho_t(z,r,\vartheta)=(z,r,\vartheta+t),
\quad t\in\mathbb R/2\pi\mathbb Z.
\end{equation}
Choose a non-decreasing function $f_C:[0,R]\rightarrow[0,2\pi]$ such that $f_C(r)\equiv 0$ near $0$ and $f_C(r)\equiv 2\pi$ near $R$. More precisely, $\tau_C$ is defined by
$$(z,r,\vartheta)\rightarrow (z,r,f_C(r)+\vartheta\pmod{2\pi}).$$
\begin{lem}\label{lem: standard isotopy}
$\tau_C$ is isotopic to the identity in $\Symp(V_C,\omega|_{V_C};Y)$.
\end{lem}
\begin{proof}
Let $f_C$ be as above, and set
\[
H:[0,1]\times[0,R]\rightarrow [0,2\pi],\quad (s,r)\rightarrow (1-s)f_C(r)+2\pi s,\qquad s\in[0,1].
\]
Then $H$ satisfies
\begin{enumerate}
\item $H(0,r)=f_C(r)$.
\item $H(1,r)\equiv 2\pi$.
\item $H(s,r)\equiv 2\pi$ when $r$ is near $R$.
\end{enumerate}
Then 
$$H_{V_C}: V_C\times[0,1]\rightarrow V_C,\quad  (z,r,\vartheta,s)\rightarrow (z,r,H(s,r)+\vartheta\pmod{2\pi})$$ 
defines a symplectic isotopy from $\tau_C$ to $id$ relative to a collar of the boundary. Since $\tau_C$ is isotopic to $id$ relative to a collar of the boundary, $\tau_C^n$ is isotopic to the identity for each $n\in \mathbb{Z}$.
\end{proof}

Let $W=\overline{M\backslash V_C}$, so $Y=\partial W$. Let $\tau_Y$ be the boundary twist on $W$ defined by this action. It is isotopic to $\tau_C$ in $\Symp(M,\omega)$. Choose a small two-sided symplectic collar
$Y\times[R-\epsilon,R+\epsilon]$, where $Y=Y\times\{R\}$.

Fix the period-$2\pi$ circle action $\rho_t$
on $[R-\epsilon, R+\epsilon] \times Y$. Choose a smooth cutoff function $\chi:[0,1]\to[0,2\pi]$ that equals
$2\pi$ near $0$ and $0$ near $1$. Define $\tau_C$ and $\tau_Y$ by
\[
\begin{aligned}
\tau_C(r,y)
 &=\rho_{\chi((R-r)/\epsilon)}(r,y),
 && R-\epsilon\le r\le R,\\
\tau_Y(r,y)
 &=\rho_{\chi((r-R)/\epsilon)}(r,y),
 && R\le r\le R+\epsilon.
\end{aligned}
\]
Both maps are extended by the identity outside
their respective collars.
\begin{lem}\label{lem: construction of a loop of symp morphism}
If $\tau_{Y}^n$ is isotopic to the identity in $\Symp(W,\omega|_W;Y)$, then there is a loop $f=\{f_t\}$ of symplectomorphisms on $M$ such that
\[
f_t(V_C)=V_C,\quad f_t(W)=W, \text{ and }
\]
\[
f_t(y,s)=(\rho_{2\pi nt}(y),s),\ (y,s)\in Y\times[R-\epsilon',R+\epsilon'].
\]
Here, $\epsilon'\ll\epsilon$ is a small positive number and $[R-\epsilon',R+\epsilon']\times Y$ is a smaller collar of $Y$.
\end{lem}

\begin{proof}
Let $H_{W,t}^{(n)}$ be an isotopy from $id$ to $\tau_Y^n$ in $W$ relative to $Y\times[R,R+\epsilon']$. By Lemma~\ref{lem: standard isotopy}, we can choose an isotopy $H_{V,t}^{(n)}$ from $id$ to $\tau_C^n$ in $V_C$ relative to $Y\times [R-\epsilon',R]$. We choose $0<\epsilon'<\epsilon$ sufficiently small
so that $\chi\equiv2\pi$ on $[0,\epsilon'/\epsilon]$. With the cutoff function $\chi$ in the canonical isotopy chosen as above, define
\[
\begin{aligned}
I_{W,t}^{(n)}(y,s)&=\bigl(\rho_{nt \chi((s-R)/\epsilon)}(y),s\bigr), && R\le s\le R+\epsilon,\\
I_{V,t}^{(n)}(y,s)&=\bigl(\rho_{nt \chi((R-s)/\epsilon)}(y),s\bigr), && R-\epsilon\le s\le R.
\end{aligned}
\]
Both paths extend by the identity away from their one-sided collars. Put
\[
L_{W,t}^{(n)}=(H_{W,t}^{(n)})^{-1}I_{W,t}^{(n)},\qquad
L_{V,t}^{(n)}=(H_{V,t}^{(n)})^{-1}I_{V,t}^{(n)}.
\]
Both are smooth based loops by Lemma~\ref{lem: isotopy to loops of symplectomorphisms}, and their restrictions are equal to
$(y,s)\mapsto(\rho_{2\pi nt}(y),s)$ on a smaller two-sided collar. Thus they glue to a loop
\[
f_t=\begin{cases}L_{V,t}^{(n)},&\text{on }V_C,\\
L_{W,t}^{(n)},&\text{on }W.
\end{cases}
\]
Since the relative isotopies $H^{(n)}_{W}$ and $H^{(n)}_{V}$ coincide with the identity on the smaller collars and $\chi\equiv 2\pi$ near $0$, the loops $L_{W}^{(n)}$ and $L_{V}^{(n)}$ both agree with
\[
(y,s)\longmapsto(\rho_{2\pi nt}(y),s)
\]
on their respective sides of a common
two-sided collar of $Y$. 

\end{proof}

The loop $f=\{f_t|t\in S^1\}$ depends on the chosen relative isotopies $H_V^{(n)}$ and $H_W^{(n)}$.
\begin{defi}\label{defi: glued loop of symplectomorphisms}
We denote $f$ by $F(C,n,H_V^{(n)},H_W^{(n)})$. 
\end{defi}
We use the same notation whenever 
$(H_V^{(n)})^{-1}I_V^{(n)}$ and $(H_W^{(n)})^{-1}I_W^{(n)}$ are smooth based loops.
Suppose that $C\cong S^2$ and $C^2=-2$, so the boundary
of its disk bundle is $Y\cong\mathbb{RP}^3$. 
\begin{lem}\label{lem: smooth trivial Dehn twist for -2 sphere}
The square of $\tau_Y$ is smoothly isotopic to the identity in $\Diff(W;Y)$.
\end{lem}
\begin{proof}
Let $\ell:S^1\to\Diff(Y)$ be the based loop determined by the $S^1$-action on $Y\cong\mathbb{RP}^3$ in \eqref{equa: circle action on partial N(C)}. Then
$[\tau_Y]\in \pi_0(\Diff(W;Y),id)$ is the image of $[\ell]$ under the homomorphism $$\partial_* :\pi_1(\Diff(Y),id)\rightarrow \pi_0(\Diff(W;Y),id).$$
By [Theorem 1.3, \cite{BamlerKleiner2019}],
$\Diff_0(Y)$ is homotopy equivalent to
$\operatorname{Isom}_0(\mathbb{RP}^3)\cong\SO(3)\times\SO(3)$, so the fundamental group of $\Diff(Y)$ is isomorphic to $\mathbb{Z}_2\times\mathbb{Z}_2$. As a result, $2[\ell]=0$ and $[\tau_Y]^2$ is smoothly trivial.
\end{proof}

\subsection{A fibered Dehn twist on a rational ruled surface}
\label{subsec: local calculation for hirzebruch surface}

Let $C=\mathbb{CP}^1$, and take the two affine charts
\[
  V_1=C\setminus\{\infty\},\qquad
  V_0=C\setminus\{0\},
\]
with coordinates $u$ on $V_1$ and $v$ on $V_0$, respectively, so that
$v=u^{-1}$ on $V_0\bigcap V_1$. We glue $\bigcup_{i=0,1}\mathbb C\times V_i\times\mathbb{CP}^1$ by the transition function
\begin{equation}\label{eq:hirzebruch-family-gluing}
(b,x,  z_0)=(b,x,u^2z_1+bu),\quad x\in V_0\bigcap V_1.
\end{equation}
In homogeneous coordinates $z_i=Z_i/W_i$, this is equivalent to $[Z_0:W_0]=[u^2Z_1+buW_1:W_1]$.
The resulting space is a holomorphic $\mathbb{CP}^1$-bundle over
$C\times\mathbb C$. Projection to the parameter $b$ defines a proper holomorphic submersion $p:\mathcal X\rightarrow\mathbb C$.
\begin{defi}\label{defi: ruled surfaces family}
We restrict the family $p:\mathcal X\rightarrow\mathbb C$ to the standard disk $\Delta=\{b\in\mathbb C|\ |b|\leq1\}$ and still denote it by $\mathcal{X}$. Set $X_b=p^{-1}(b)$, and let $q_b:X_b\to C$ denote the ruling.
\end{defi}
The central fiber $X_0$ is isomorphic to a Hirzebruch surface $\mathbb F_2$, and
$X_b\cong\mathbb F_0=\mathbb{CP}^1\times\mathbb{CP}^1$ for
$b\neq0$.  The central fiber contains the negative section $S_0^-=\{z_i=0\}$ such that $(S_0^-)^2=-2$.

Recall the logarithmic tangent sequence
\begin{equation}
0\rightarrow T_X(-\log D)\rightarrow T_X\rightarrow\mathcal N_{D|X}\rightarrow 0
\end{equation}
for a pair $(X,D)$ consisting of a complex surface and a holomorphic curve, and its associated long exact sequence
\begin{equation}\label{equa: long exact sequence}
\cdots \xrightarrow{i_*} H^1(X,T_X) \xrightarrow{\rho_*} H^1(D,\mathcal N_{D|X})\xrightarrow{\partial} H^2(X,T_X(-\log D))\rightarrow \cdots
\end{equation}
When $(X,D)=(\mathcal{X}_0,S^-_0)$, $H^2(X,T_X(-\log D))=\{0\}$ and $\rho_*$ is surjective.
By \cite{KodairaSpencer1960}, we have the following result.
\begin{pro}\label{pro: Kahler families on ruled surfaces}
Let $\rho_*:
H^1(\mathcal X_{0},T_{\mathcal X_{0}})
\longrightarrow
H^1(S^-_{0},
\mathcal N_{S^-_{0}|\mathcal X_{0}})$ be the map induced by restriction to $S^-_{0}$ followed by projection from $T_{\mathcal X_{0}}|_{S^-_{0}}$ to $\mathcal N_{S^-_{0}|\mathcal X_{0}}$. Then 
\begin{equation}\label{equa: restriction of KS map}
\rho_*\circ \KS:
T_0\Delta
\longrightarrow
H^1(S^-_{0},
\mathcal N_{S^-_{0}|\mathcal X_{0}})
\end{equation}
is an isomorphism.
\end{pro}

\begin{proof}
By [Theorem II.28, \cite{Manetti2004}], the semi-universal
deformation space of $\mathcal X_0\cong\mathbb F_2$ is
smooth and one-dimensional. In particular,
$h^1(\mathcal X_0,T_{\mathcal X_0})=1$.

Recall that $u$ and $v$ are the coordinates on the two
standard charts of the base $\mathbb{CP}^1$, and $z_0,z_1$
are the corresponding fibre coordinates, with
\[
v=u^{-1},\qquad z_0=u^2z_1+bu.
\]
Let $\partial_b=(\partial/\partial b)|_{b=0}\in T_0\Delta$.
By the \v{C}ech formula for the Kodaira--Spencer map
[Formula I.33, \cite{Manetti2004}], we get
\[
\KS(\partial_b)
=[u\partial_{z_0}]
\in H^1(\mathcal X_0,T_{\mathcal X_0}),
\]
where brackets denote the cohomology class of the
indicated \v{C}ech cocycle.

The map $\rho_*$ is induced by restriction to $S^-_0$
followed by projection to its normal bundle
$\mathcal N_{S^-_0|\mathcal X_0}\cong
\mathcal O_{\mathbb{CP}^1}(-2)$.
Since $S^-_0$ is locally given by $z_i=0$,
we also use $\partial_{z_i}$ to denote the local frames of $\mathcal N_{S^-_0|\mathcal X_0}$. On the central fibre,
$z_0=u^2z_1$, so $\partial_{z_0}=u^{-2}\partial_{z_1}$.
Consequently,
\[
\rho_*\KS(\partial_b)
=[u\partial_{z_0}]
=[u^{-1}\partial_{z_1}]
\in H^1(S^-_0,\mathcal N_{S^-_0|\mathcal X_0}),
\]
which is
a nonzero generator. Since
\[
\dim_{\mathbb C}T_0\Delta
=h^1(S^-_0,\mathcal N_{S^-_0|\mathcal X_0})=1,
\]
the map $\rho_*\circ\KS$ is an isomorphism.
\end{proof}
The infinity sections
\begin{equation}\label{eq:hirzebruch-infinity-sections}
  S_b^+=\{z_i=\infty\}\subset X_b
\end{equation}
form a holomorphic subfamily, and $[S^+_b]^2=2$ for each $b$.

Let $N=\mathcal O_C(2)$ be the line bundle over $C$ with fiber coordinates $\eta_i$ over $V_i$ and transition relation $\eta_0=u^{-2}\eta_1$ on $V_0\bigcap V_1$.
Let $p_N:N\to C$ be the bundle projection, and let
$s_b^+:C\to X_b$ denote the isomorphism from $C$ to $S^+_b$.
\begin{lem}\label{lem:hirzebruch-relative-tubular-trivialization}
There is a smooth trivialization
\[
  F:\mathcal X|_\Delta\longrightarrow X_1\times\Delta,
  \qquad F|_{X_b}=(F_b,b),
\]
and a smooth family of embeddings $\iota_b:N\hookrightarrow X_b$ such that 
\begin{enumerate}
\item $F_1=\mathrm{id}$ and $q_1\circ F_b=q_b$,
\item $q_b\circ\iota_b=p_N$ and $\iota_b(x,0)=s_b^+(x)$, 
\item $F_b\circ\iota_b=\iota_1$.
\end{enumerate}
In particular, $F$ can be considered as a relative trivialization $(\mathcal X|_\Delta,\mathcal U^+)\cong(X_1,U_{1,\rho}^+)\times\Delta$, where $\mathcal U^+=\bigcup_{b\in\Delta}U_{b,\rho}^+=\bigcup_{b\in\Delta}\iota_b(D_\rho(N))$.
\end{lem}
\begin{proof}
Define $a_i\in C^\infty(V_i)$ by $a_0(v)=\frac{\overline v}{1+|v|^2}$, $a_1(u)=-\frac{\overline u}{1+|u|^2}$.
On $V_0\bigcap V_1$, we have $\frac{\overline v}{1+|v|^2}=u/(1+|u|^2)$, and therefore
\begin{equation}\label{equa: functions a_0,a_1}
  a_0-u^2a_1
  =\frac{u+u^2\overline u}{1+|u|^2}=u.
\end{equation}
Replace the coordinates of $X_b$ by $(x,\xi_i)=(x,z_i-ba_i(x))$. For each $x\in V_0\bigcap V_1$,
\[
  \xi_0=z_0-ba_0
  =u^2z_1+bu-ba_0
  =u^2(z_1-ba_1)
  =u^2\xi_1.
\]
Thus the transition functions of $X_b$ become independent of $b$. 

Define $\iota_b:N\to X_b$ to be a map such that
\begin{equation}\label{eq:hirzebruch-tubular-coordinates}
\xi_i\bigl(\iota_b(x,\eta_i)\bigr)=\eta_i^{-1}, \quad q_b(\iota_b(x,\eta_i))=x,\quad (\eta_i\ne0). 
\end{equation}
On $V_0\bigcap V_1$, we have $\eta_0^{-1}=u^2\eta_1^{-1}$ and
$\xi_0=u^2\xi_1$, thus $\iota_b$ is a well-defined embedding. %

In the original homogeneous coordinates on $X_b$,
\begin{equation}\label{eq:hirzebruch-tubular-embedding}
  \iota_b(x,\eta_i)
  =\bigl(x,[1+ba_i(x)\eta_i:\eta_i]\bigr).
\end{equation}
The formula preserves the base point and sends $\eta_i=0$
to $[1:0]$. Therefore we have
\[
q_b\circ\iota_b=p_N,
  \qquad
\iota_b(x,0)=s_b^+(x).
\]
For each $b\in\Delta$, the local diffeomorphisms $F_{b,i}:V_i\times \mathbb{CP}^1\rightarrow V_i\times \mathbb{CP}^1$ are defined by
\[
  (x,[Z_i:W_i])  \rightarrow\bigl(x,[Z_i-(b-1)a_i(x)W_i:W_i]\bigr),
  \qquad i=0,1.
\]
By \eqref{equa: functions a_0,a_1}, $z_0-(b-1)a_0=u^2\bigl(z_1-(b-1)a_1\bigr)+u$, so the maps $F_{b,i}$ agree on the overlap. Thus we have a smooth family of diffeomorphisms $\{F_b:X_b\to X_1|b\in \Delta\}$.
Their smooth dependence on $b$ gives the trivialization
\[
  F:\mathcal X|_\Delta\xrightarrow{\cong}X_1\times\Delta,
  \qquad F|_{X_b}=(F_b,b),
  \qquad F_1=\mathrm{id},\quad q_1\circ F_b=q_b.
\] 
And $F_b\circ\iota_b=\iota_1$ since
\[
\begin{aligned}
F_b\circ\iota_b(x,\eta_i)=\bigl(x,[1+ba_i(x)\eta_i-(b-1)a_i(x)\eta_i:\eta_i]\bigr)=\bigl(x,[1+a_i(x)\eta_i:\eta_i]\bigr).
\end{aligned}
\]
\end{proof}
The restriction of $\mathcal X$ to $\partial\Delta$ admits the circle action $$G_t(b,x,z_i)=(tb,x,tz_i),\quad t\in S^1.$$
The action respects the gluing on $V_0\bigcap V_1 \times \mathbb{C}$ since
$$tz_0=u^2(tz_1)+(tb)u,$$
and $G_t$ is well-defined.
Set $g_t=G_t|_{X_1}:X_1\longrightarrow X_t$ and $h_t=F_t\circ g_t$.
\begin{lem}\label{lem:hirzebruch-circle-action-on-tube}
Let $R_t(x,\eta)=(x,t\eta)$ be the natural circle action on $N$. Then
\begin{equation}\label{eq:hirzebruch-circle-action-tubular}
  G_t\circ\iota_b=\iota_{tb}\circ R_{t^{-1}},
  \qquad
  h_t\circ\iota_1=\iota_1\circ R_{t^{-1}}.
\end{equation}
Moreover, the maps $h_t$ form a smooth $S^1$-action on $X=X_1$
fixing $S_1^+$ pointwise.
\end{lem}
\begin{proof}
By the proof of
Lemma~\ref{lem:hirzebruch-relative-tubular-trivialization}, 
\[
G_t\circ\iota_b(x,\eta_i)=  \bigl(x,[t+tb\cdot a_i(x)\eta_i:\eta_i]\bigr)=\bigl(x,[1+tb\cdot a_i(x)(t^{-1}\eta_i):t^{-1}\eta_i]\bigr)=\iota_{tb}\circ R_{t^{-1}}(x,\eta_i).
\]
This proves the first identity. For the second identity, since
$F_t\circ\iota_t=\iota_1$, we have
$$h_t\circ \iota_1=F_t\circ(g_t\circ \iota_1)=F_t\circ \iota_t\circ R_{t^{-1}}=\iota_1\circ R_{t^{-1}}. $$ 
On $X_1$, $h_t$ is represented by
\begin{equation}\label{equa: rotation h_t}
(x,z_i)\mapsto\bigl(x,a_i(x)+t(z_i-a_i(x))\bigr).
\end{equation}
Thus $h_t\equiv id$ when $z_i=\infty$, $h_s\circ h_t=h_{st}$, and $h_1=\mathrm{id}$.
\end{proof}
Equip $N=\mathcal O_C(2)$ with the standard Hermitian metric $h_N$, and write $r(\eta)=\|\eta\|_{h_N}$ for the Hermitian norm of
$\eta\in N_x$.
In the two holomorphic trivializations above, it is given by
\begin{equation}\label{eq:hirzebruch-hermitian-radius}
  r(\eta)^2=h_{N,x}(\eta,\eta)
  =\frac{|\eta_1|^2}{(1+|u|^2)^2}
  =\frac{|\eta_0|^2}{(1+|v|^2)^2}.
\end{equation}

These expressions agree on $V_0\bigcap V_1$ because $v=u^{-1}$ and
$\eta_0=u^{-2}\eta_1$. For each small enough $\rho>0$, set
\[
  D_\rho(N)=\{r\le\rho\},\qquad S_\rho(N)=\{r=\rho\},
  \qquad U_{b,\rho}^+=\iota_b(D_\rho(N)),
\]
and
\begin{equation}\label{equa: complement N, hypersurface P }
  \mathcal N_{b,\rho}=X_b\setminus\operatorname{Int}(U_{b,\rho}^+),\qquad
  P_{b,\rho}=\partial\mathcal N_{b,\rho}=\iota_b(S_\rho(N)).
\end{equation}
Since $\deg N=2$, we have $P_{b,\rho}\cong\mathbb{RP}^3$. Away from the zero section, write $\eta_i=s_i e^{i\vartheta_i}$ over $V_i$, where $s_i=|\eta_i|$.
For $t=e^{2\pi i\tau}$, equation~\eqref{eq:hirzebruch-circle-action-tubular} gives
\begin{equation}\label{equa: h as a rotation}
h_t\bigl(\iota_1(x,s_i e^{i\vartheta_i})\bigr)
=\iota_1\bigl(x,s_i e^{i(\vartheta_i-2\pi\tau)}\bigr).
\end{equation}
Since multiplication by $t^{-1}$ preserves the Hermitian norm $r$,
this circle action restricts to $P_{1,\rho}=\iota_1(S_\rho(N))$.\\
Let $J$ be the standard complex structure of $N$, and
set 
$$d^c=\frac{i}{2}(\bar\partial_J-\partial_J),\quad\sigma=\frac{1}{2\pi}dd^c\log(1+|u|^2).$$ 
Identify $C\subset N$ with the zero section and set $\beta=d^c\log r^2$
on $N\setminus C$. Over $V_1$, this is equivalent to
\[
  \beta=d\vartheta_1-2p_N^*d^c\log(1+|u|^2).
\]
Let $\partial_\vartheta$ denote the infinitesimal generator of
$\theta\mapsto R_{e^{i\theta}}$, so that locally
$\partial_\vartheta=\partial_{\vartheta_i}$. Then
\begin{equation}\label{equa: local connection form on hirzebruch surface }  \beta(\partial_\vartheta)=1,\qquad d\beta=-4\pi p_N^*\sigma.
\end{equation}
Since $R_t$ is $J$-holomorphic
and preserves $r$, we have
$R_t^*\beta=\beta$. Fix $c>0$, and define a $2$-form on $D_{\rho}(N)$: 
\begin{equation}\label{equa: Omega_N}
\Omega_N
=p_N^*\sigma+c\,dd^c(r^2)=p_N^*\sigma+cd(r^2\beta),
\end{equation}
$\Omega_N$ becomes a symplectic form on $D_{\rho}(N)$ when $c$ and $\rho$ are small enough. Also, we can see that $R_t^*\Omega_N=\Omega_N$ for each $t\in S^1$.

Set $\lambda=\left(cr^2-\frac{1}{4\pi}\right)\beta$, we have $d\lambda=\Omega_N$ on $D_{\rho}(N)\setminus C$ by \eqref{equa: Omega_N}. Define
\begin{equation}\label{eq:hirzebruch-boundary-contact-form}
\alpha_\rho=\lambda|_{S_\rho(N)}
  =\left(c\rho^2-\frac{1}{4\pi}\right)\beta|_{S_\rho(N)}.
\end{equation}
\begin{lem}
Set $\widehat\alpha_\rho=(\iota_1^{-1})^*\alpha_\rho$, it is a contact $1$-form on $P_{1,\rho}$.
\end{lem}
\begin{proof}
Since
\begin{equation}\label{equa: property of Omega_N}
\begin{aligned}
\Omega_N
=p_N^*\sigma+c\,d(r^2\beta) =(1-4\pi cr^2)p_N^*\sigma+2cr\,dr\wedge\beta,
\end{aligned}
\end{equation}
we have
\[
\begin{aligned}
d\alpha_\rho
&=(1-4\pi c\rho^2)(p_N^*\sigma)|_{TS_\rho(N)}
=\Omega_N|_{TS_\rho(N)},\\
\alpha_\rho\wedge d\alpha_\rho
&=-4\pi\left(c\rho^2-\frac{1}{4\pi}\right)^2
(\beta\wedge p_N^*\sigma)|_{S_\rho(N)}\ne0.
\end{aligned}
\]
thus $\alpha_\rho$ is a contact form on $S_{\rho}(N)$, and $\widehat\alpha_\rho=(\iota_1^{-1})^*\alpha_\rho$ is a contact $1$-form on $P_{1,\rho}$.
\end{proof}
By
\eqref{eq:hirzebruch-circle-action-tubular} and the property of $\beta$,
\begin{equation}\label{eq:hirzebruch-strict-contact-action}
(h_t|_{P_{1,\rho}})^*\widehat\alpha_\rho
  =\widehat\alpha_\rho,\quad t\in S^1
\end{equation}
for each small $\rho$. Since $\beta(\partial_\vartheta)=1$ and
$d\beta$ is horizontal, $h_t|_{P_{1,\rho}}$ is the normalized Reeb circle action.

Let $\mathcal J_b$ denote the complex structure of $X_b$, and set
$J_b=(F_b)_*\mathcal J_b$ on $X=X_1$ and
$\widehat J_b=(\iota_1^{-1})_*J_b=(\iota_b^{-1})_*\mathcal J_b$ on $N$.
\begin{lem}\label{lem:hirzebruch-common-tame-local-model}
When $\rho$ is small enough, $\Omega_N$ tames
$\widehat J_b$ for every $b\in\Delta$.
\end{lem}
\begin{proof}
By \eqref{eq:hirzebruch-tubular-embedding}, the holomorphic
coordinate $w_i:=W_i/Z_i=1/z_i$ near $S_b^+$ satisfies
\[ w_i(\iota_b(x,\eta_i))
=\frac{\eta_i}{1+ba_i(x)\eta_i}
=\eta_i+O(|\eta_i|^2),
\]
thus $\widehat J_b=J$ on $TN|_C$. Since $\Omega_N$ is compatible with $J$, it tames $\widehat J_b$ along $C$.
By compactness of $C\times\Delta$ and openness of tameness, $\Omega_N$ tames $\widehat J_b$ on $D_\rho(N)$ for every $b$ when $\rho$ is sufficiently small.
\end{proof}

For an integrable complex structure $J$, let $\mathcal K_J^c$ denote its K\"ahler cone. \begin{lem}\label{lem: a family of symp forms on (X,S^+)}
Let $\{\kappa_b\in\mathcal K^c_{J_b}\mid b\in\Delta\}$ be a smooth family such that $a:=\langle\kappa_b,[S^+]\rangle$ is independent of $b$. For any area form $\sigma_0$ on $C$ with $\int_C\sigma_0=a$, there is a smooth family of $J_b$-K\"ahler forms $\eta_b$ such that
\[
[\eta_b]=\kappa_b,\qquad
(s_1^+)^*\eta_b=\sigma_0.
\]
\end{lem}
\begin{proof}
The argument in [Lemma 2.3, \cite{DuLi2026II}], which is a family version of [Theorem $4.1$, \cite{OrneaVerbitsky2007}], applies to the family of complex structures $J_b$ and the section $S^+=s_1^+(C)\subset X$.
\end{proof}

\begin{lem}\label{lem: gluing of symp family on Delta}
There is a smooth family $\{\theta_b|b\in \Delta\}$ of symplectic forms on $X$ such that
\begin{enumerate}
\item $\theta_b$ tames $J_b$ for each $b\in \Delta$,
\item $[\theta_b]$ is equal to a constant class $\kappa\in H^2(X;\mathbb{R})$, %
\item $\iota_1^*\theta_b=\Omega_N$ on a neighborhood of $D_{r_0}(N)$ for a small $r_0>0$.
\end{enumerate}
\end{lem}
\begin{proof}
Using the identification $\{F_b|b\in\Delta\}$, define $[S^+],[S^-]\in H_2(X_1;\mathbb R)$ by $[S^+]=(F_b)_*[S_b^+]$ and $[S^-]=(F_0)_*[S_0^-]$. Set
\begin{equation}
\mathcal P^+(X)=\{a\in H^2(X;\mathbb{ R})|a^2>0,\langle a,\ [S^+]\rangle>0\}.
\end{equation}
This is the component of the positive cone of $X_1$ which contains its K\"ahler classes. Then the tamed cone 
\begin{equation}
\mathcal K_J^t
:=
\{[\omega]\in H^2(X;\mathbb R)| \omega\text{ tames }J\}
\end{equation}of $J_b$ is equal to
\begin{equation}\label{eq: ruled Kahler cone formula}
\mathcal K_{J_b}^t  =
\begin{cases}
\{\kappa\in\mathcal P^+(X)\mid
\langle\kappa,[S^-]\rangle>0\},& b=0,\\[2mm]
\mathcal P^+(X),& b\neq0.
\end{cases}
\end{equation}
We can get this result from the numerical characterization of the K\"ahler cone in
[Theorem~0.1, \cite{DemaillyPaun2004}] and the comparison between compatible cone and tamed cone in
[Corollary~1.4, \cite{LiZhang2007}].

Choose a constant class $\kappa\in\mathcal K^c_{J_0}$ such that
$\langle\kappa,[S^+]\rangle=\int_C\sigma$; by the cone formula it is K\"ahler for every $J_b$.
By Lemma~\ref{lem: a family of symp forms on (X,S^+)}, there is a smooth family $\theta_b'$ representing $\kappa$, compatible with $J_b$, and satisfying $(s_1^+)^*\theta_b'=\sigma$.

Now we apply the ``gluing'' of symplectic forms on  $D_\rho(N)$. Set $\eta_b' = \iota_1^*\theta_b'$, which tames $\widehat J_b$ and agrees with $\Omega_N$ on the zero section. To complete the proof of the lemma, we take a smaller tubular neighborhood $D_{r_0}(N)\subset D_\rho(N)$, and a smooth family of symplectic forms $\{\widehat\eta_b|b\in\Delta\}$ on $D_\rho(N)$ such that $\widehat\eta_b$ tames $\widehat J_b$, $[\widehat\eta_b]=[\eta_b']\in H^2(D_\rho(N);\mathbb{R})$ for each $b\in\Delta$, and
\begin{equation}\label{equa: extension condition of symp forms}
\widehat\eta_b=
\begin{cases}
\eta_b', & \text{ on a neighborhood of }\partial D_\rho,\\
\Omega_N, & \text{ on a neighborhood of } D_{r_0},
\end{cases}
\end{equation}
The following proof is similar to the gluing of symplectic forms in 
\cite{Wendl2013}.

Let $H_t(x,z)=(x,tz)$, $0\le t\le1$, be the radial homotopy on $D_\rho(N)$. Since $\eta_b'-\Omega_N$ is exact on $D_\rho(N)$ and $\eta_b'-\Omega_N=0$ on $C$ for each $b\in\Delta$, the radial homotopy operator
\[
(\lambda_b)_p(v):=\int^1_0(\Omega_N-\eta_b')_{H_t(p)}\bigl(\frac{\partial H_t(p)}{\partial t},(dH_t)_p(v)\bigr)\,dt
\]
defines a smooth family of $1$-forms on $D_\rho(N)$ such that
\[
d\lambda_b=\Omega_N-\eta_b',\quad \lambda_b|_{C}=0,\quad b\in\Delta.
\]
Both $D_\rho(N)$ and $\Delta$ are compact, so there is a constant $K>0$ such that
\[
|\lambda_b|\le Kr.
\]
Let $r_0$ be a positive number such that $r_0<\rho$. Let
$h:[0,1]\to[0,1]$ be a smooth function with
\[
h(s)=
\begin{cases}
1, & s \text{ is close to } 0,\\
0, & s \text{ is close to }1.
\end{cases}
\]
and define a smooth cutoff function $\chi=\chi(r)$
by
\[
\chi(r)=
\begin{cases}
1,&0\le r\le r_0,\\
h\left(\dfrac{\log r-\log r_0}{\log(\rho/r_0)}\right),&r_0\le r\le\rho.
\end{cases}
\]
Then $\chi(r)=0$ near $r=\rho$, $\chi(r)=1$ near $r=r_0$ and
\[
|\chi'(r)|
\le
\frac{C_0}
{r\log(\rho/r_0)}
\]
for some constant $C_0>0$. 
Define $\widehat\eta_b
:=
\eta_b'+d(\chi\lambda_b)$. Since $\chi(r)=1$ near $r=r_0$, $\widehat\eta_b$ agree with $\Omega_N$ there, while $\chi=0$ near $\partial D_\rho(N)$, so
$\widehat\eta_b$ agree with $\eta_b'$ there. As a result, $\{\widehat\eta_b|b\in\Delta\}$ can be extended to a smooth family of closed $2$-forms satisfying \eqref{equa: extension condition of symp forms}. Since $d\lambda_b=\Omega_N-\eta_b'$, we have
\[
\begin{aligned}
\widehat\eta_b
&=
\eta_b'+\chi\,d\lambda_b+d\chi\wedge\lambda_b\\
&=
(1-\chi)\eta_b'
+\chi\Omega_N
+d\chi\wedge\lambda_b.
\end{aligned}
\]
Let $g$ be a Riemannian metric on $D_\rho(N)$. Since both $\eta_b'$ and $\Omega_N$ tame $\widehat J_b$, there is a positive number $c$ such that
\begin{equation}
(1-\chi)\eta_b'(v,\widehat J_bv)+\chi\Omega_N(v,\widehat J_bv)\ge c 
\end{equation}
for any $b\in \Delta$, any $x\in D_{\rho}(N)$ and unit vector $v\in T_xD_\rho(N)$. To get symplectic forms taming $\widehat J_b$, we choose $\chi$ so that $(d\chi\wedge\lambda_b)(v,\widehat J_bv)$ is small for every unit vector $v\in T_xD_\rho(N)$.

By the definition of $\chi$,
\[
|d\chi\wedge\lambda_b|
\le
K\,r|\chi'(r)|
\le
\frac{C_0K}
{\log(\rho/r_0)}.
\]
Hence, by choosing $r_0$ sufficiently small, we can ensure that
$\|d\chi\wedge\lambda_b\|_{C^0}\ll c$. As a result, $\widehat\eta_b$ tames $\widehat J_b$ for every $b$. Define
\begin{equation}
\theta_b=\begin{cases}
        \theta_b', \quad \text{ on } X\backslash \iota_1(D_\rho(N)),\\
        (\iota_1^{-1})^*\widehat\eta_b,\quad \text{ on } \iota_1(D_\rho(N))
    \end{cases},\quad b\in\Delta.
\end{equation}
The difference $\theta_b-\theta_b'$ is globally exact, so $[\theta_b]=\kappa$. These forms provide the desired family of symplectic forms in this Lemma.
\end{proof}
We set $\theta=\theta_1$ on $X=X_1$, set $U^+=\iota_1(D_{r_0}(N))$, $V=X\setminus\operatorname{Int}(U^+)$, $P=\partial U^+$ and $\alpha=\widehat{\alpha}_{r_0}$.

Applying the gluing argument in the proof of Lemma \ref{lem: gluing of symp family on Delta}, we also get the following Lemma.
\begin{lem}\label{lem: generalized negative inflation in rational surface}
There is a smooth compact family of symplectic forms $\{\tilde{\theta}_b|b\in D^2\}$ on $X$ such that
\begin{enumerate}
\item The restriction of $\tilde{\theta}_b$ is independent of $b$ near $U^+$. In particular, $\int_{S^+}\tilde{\theta}_b=\int_{S^+}\theta$,
\item $\tilde{\theta}_t=\theta$ for each $t\in \partial D^2$,
\item $\langle[\tilde{\theta}_0],[S^-]\rangle=0$.
\end{enumerate}
\end{lem}
\begin{proof}
Let $S^+$ be the symplectic sphere in $(X,\theta)$ of self-intersection $2$. Set $a=\int_{S^+}\theta$ and choose $\kappa'=(a/2)\PD[S^+]$. By the description of the K\"ahler cone of $(X,J_1)\cong\mathbb F_0$, $\kappa'$ is a K\"ahler class, and
\[
\langle\kappa',[S^+]\rangle=\langle\kappa,[S^+]\rangle=a,\qquad
\langle\kappa',[S^-]\rangle=0.
\]
By [Theorem 4.1, \cite{OrneaVerbitsky2007}], there is a $J_1$-K\"ahler form $\tilde{\theta}'$ in the class $\kappa'$ with $\tilde{\theta}'|_{S^+}=\theta|_{S^+}$. Thus $\langle[\tilde{\theta}'],[S^-]\rangle=0$. Applying the gluing argument in Lemma \ref{lem: gluing of symp family on Delta}, we get a symplectic form $\tilde{\theta}$ cohomologous to $\tilde{\theta}'$, coinciding with $\theta$ near $U^+$ (after shrinking $U^+$ if necessary), and taming $J_1$.

We take a smooth function $f:D^2 \rightarrow [0,1]$ such that $f|_{\partial D^2}\equiv 1$ and $f(0)=0$, and set 
$\tilde{\theta}_b:=f(b)\theta+(1-f(b))\tilde{\theta}$. Both $\theta$ and $\tilde\theta$ tame $J_1$ and they agree near $U^+$; hence every $\tilde\theta_b$ is symplectic and coincides with $\theta$ near $U^+$.
\end{proof}

\begin{lem}\label{lem: a loop of symplectomorphism on X}
There is a based loop $\{f_t|t\in S^1\}$ in
$\Symp(X,\theta)$ preserving $U^+$ and its complement,
with $f_1=id$. Moreover, on one fixed two-sided collar of $P=\partial U^+$, the loop has the exact expression
\[
f_t\circ\iota_1=\iota_1\circ R_{t^{-1}}.
\]
In particular $f_t|_P=h_t|_P$.

There is a disk family of diffeomorphisms $\{\psi_b|b\in\Delta\}$ on $X$ such that $\psi_1=id$ and $(\psi_t^{-1})_*J_t$ is tamed by $\theta$ for each $t\in S^1$.
\end{lem}
\begin{proof}
Set $U_t^+:=F_t^{-1}(U^+)$. For each $t\in S^1$, both $(g_t^{-1})^*\theta$ and $F_t^*\theta_t$ tame $\mathcal J_t$ and $(g_t^{-1})^*\theta=F_t^*\theta_t$ near $U^+_t$ by the $R_t$-invariance of $\Omega_N$. For each $t\in \partial\Delta$, $h_t=F_t\circ g_t$ is isotopic to $id$; hence $(g_t^{-1})^*\theta$ and $F_t^*\theta_t$ are cohomologous. Then $$\theta_{t,s}:=sF_t^*\theta_t+(1-s)(g_t^{-1})^*\theta,\quad s\in[0,1]$$ defines an isotopy between the loops relative to a neighborhood of $U^+_t,t\in S^1$. Since $H^1(U^+;\mathbb R)=0$, by the parametrized relative Moser isotopy, there is a smooth family of diffeomorphisms $\phi_t:X_t\to X_t$, $t\in S^1$, with $\phi_1=id$, such that
\begin{enumerate}
    \item $\phi_t=id$ near $U^+_t$ for each $t$,
    \item $\phi_t^*(g_t^{-1})^*\theta=F_t^*\theta_t$,
    \item ${F_t\circ \phi_t\circ F_t^{-1}}$ is null-homotopic in $\Diff_0(X)$ relative to a neighborhood of $U^+$.
\end{enumerate}

As in Lemma \ref{lem: gluing of symp family on Delta}, the elements in $\{\theta_b|b\in \Delta\}$ admit constant cohomology class and are constant near $U^+$. By the parametrized relative Moser isotopy, there is a family $\psi_b$ of diffeomorphisms such that 
\begin{enumerate}
\item $\psi_1=id$,
\item $\psi_b^*\theta_b=\theta$,
\item $\psi_b=id$ near $U^+$ for each $b\in\Delta$. 
\end{enumerate} 
Since $(g_t)^*(\phi_t^{-1})^*(F_t)^*\theta_t=\theta$ and $\psi_t^*\theta_t=\theta$ for each $t\in \partial\Delta$, it follows that 
\begin{equation}\label{equa: definition of f}
f_t:=\psi_t^{-1}\circ F_t\circ
\phi_t^{-1}\circ g_t,\quad t\in \partial\Delta
\end{equation}
is a based loop in $\Symp(X,\theta)$. Since the diffeomorphisms $\psi_t$ and ${F_t\circ \phi_t\circ F_t^{-1}}$ coincide with the identity in a neighborhood of $U^+$ for each $t\in \partial\Delta$, $f_t$ agrees with $h_t=F_t\circ g_t$ there. In particular, $f_t$ preserves $U^+$ and its complement, and $f_t=h_t$ on a two-sided collar of $P$.

Since $\theta_t$ tames $J_t$ and
$\psi_t^*\theta_t=\theta$, the symplectic
form $\theta$  tames $(\psi_t^{-1})_*J_t$ for each $t\in S^1$.
\end{proof}
\begin{defi}\label{defi: f_X}
We define $f_X:=\{f_t|t\in S^1\}$ and $f_X^n:=\{f_{t^n}|t\in S^1\}$ for $n\in\mathbb Z$.
\end{defi}
From the construction of $f_t$, we can see the following result. \begin{cor}\label{cor: f is homotopic to h}
$f_X$ is homotopic to $\{h_t|t\in S^1\}$ as a based loop in $\Diff_0(X)$.
\end{cor}
\begin{proof}
Put $\Phi_t=F_t\phi_tF_t^{-1}$, it is null-homotopic in $\Diff_0(X)$. By the proof of Lemma \ref{lem: a loop of symplectomorphism on X}, the loop $\{\psi_t|t\in \partial\Delta\}$ is also contractible. Since $\{\psi_t\}$, $\{\Phi_t\}$ are null-homotopic in $\Diff_0(X)$ and $f_t=\psi_t^{-1}\Phi_t^{-1}h_t$, the conclusion follows.

\end{proof}

Let $V=\overline{X\backslash U^+}$, and set
$\widehat f_s=f_{e^{2\pi is}}$, $s\in\mathbb R/\mathbb Z$.
By Lemma~\ref{lem: a loop of symplectomorphism on X},
$\widehat f_s=\rho_{2\pi s}$ on a fixed two-sided collar of $P=\partial V$.
For every $n\in\mathbb Z$, let $I_{\pm,s}^{(n)}$ be the canonical isotopies from $id$ to the respective boundary twists $\tau_C^n$ on $V$ and $\tau_P^n$ on $U^+$, chosen so that $I_{\pm,s}^{(n)}=\rho_{2\pi ns}$ on this collar.
\begin{defi}\label{defi: isotopies between tau_C, tau_Y to id}
Let $X_-=V$, $X_+=U^+$, $\tau_-=\tau_C$, and $\tau_+=\tau_P$. We define relative symplectic isotopies
\[
h_{\pm,s}^{(n)}:=I_{\pm,s}^{(n)}\circ
(\widehat f_{ns}|_{X_\pm})^{-1},\qquad s\in[0,1]
\]
from $id$ to $\tau_\pm^n$, relative to the collars of $P$.
\end{defi}
As in the proof of Lemma \ref{lem: construction of a loop of symp morphism},
\[
(h_{\pm,s}^{(n)})^{-1}I_{\pm,s}^{(n)}
=\widehat f_{ns}|_{X_\pm},
\]
thus
$F(C,n,h_-^{(n)},h_+^{(n)})=f_X^n$.
\section{Family Seiberg--Witten theory}\label{sec: FSW-Kronheimer}
\subsection{Family Seiberg--Witten equations and the parameter spaces}\label{sec: FSW}
We first recall the definition and basic properties of the family Seiberg--Witten invariant, generally following the notation in \cite{LiLiu2001}. Consider a smooth fiber bundle $\mathcal{X}\rightarrow B$, where the fiber of the bundle is diffeomorphic to a connected, closed, smooth, oriented $4$-dimensional manifold $M$ with $b^+(M)\ge 1$, and the base $B$ is an oriented smooth manifold, possibly with nonempty boundary. Write $M_b$ for the fiber over $b\in B$, and let $T({\mathcal{X}/B})$ be the vertical tangent bundle of $\mathcal{X}$. We choose a family of metrics $\{g_b\}$ on $T({\mathcal{X}/B})$, which defines a principal $\SO(4)$ bundle of frames, $\Fr \rightarrow\mathcal X$.

Let $\mathcal{L}$ be a family $\spinc $ structure on the frame bundle $\Fr$, and let $S^+$ and $S^-$ be the spinor bundles. The Clifford multiplication from $\T^*(\mathcal{X}/B)\otimes S^+ $ to $ S^-$ induces a family of quadratic maps $\sigma_b: \Gamma(S_b^+)\to i\Gamma(\Lambda_b^+)$. Let $L=\det(S^+)$, with $c_1(L_b)=[iF_{A_b}/(2\pi)]$, and let $A=\{A_b|b\in B\}$ be a smooth family of $\U(1)$-connections on $L$. Together with the family of Levi-Civita connections on $T({\mathcal{X}/B})$, $A=\{A_b|b\in B\}$ determines a family of covariant derivatives on $S^+$ and the associated Dirac operators ${D}_{A_b}: \Gamma(S_b^{\pm})\to \Gamma(S_b^{\mp})$.

We define the configuration space for $\mathcal{L}$ to be
\begin{align}
\mathcal C=\coprod_{b\in B}\{b\}\times\mathcal C_b=\coprod_{b\in B}\{b\}\times\mathcal A(L_b)\times\Gamma(S_b^+),
\end{align}
where $\mathcal A(L_b)$ denotes the space of unitary connections on $L_b$.

And we define the parameter space for the family Seiberg--Witten equations on $\mathcal X/B$ to be 
\begin{align}\label{equa: definition of Parameter space}
\Gamma(\mathcal{X})=\{(g,\mu)|\mu_b \text{ is a real }g_b\text{-self-dual $2$-form for every } b\in B\},
\end{align}
and we abbreviate $\Gamma(\mathcal{X})$ to $\Gamma$ when the underlying smooth family is clear. 

Each pair $(g, \mu)\in \Gamma$ defines a family of Seiberg--Witten equations on $\mathcal C$:
\begin{equation}\label{equation: FSW equation}
\left\{
\begin{aligned}
  D_{A_b}\psi_b & = 0, \\
  F^+_{A_b } & = \sigma_b(\psi_b)+i\mu_b.
\end{aligned}
\right.
\end{equation}
Let $\mathfrak{sw}_{(g,\mu)}(\mathcal{L})=\bigcup_{b\in B}\mathfrak{sw}_{(g_b,\mu_b)}(\mathcal{L})$ be the space of solutions to  \eqref{equation: FSW equation}. Set $\mathcal{G}_b=\Map(M_b,\U(1))$. The action
$u_b\cdot(A_b,\psi_b)=(A_b+2u_b^{-1}du_b,u_b^{-1}\psi_b)$ preserves $\mathfrak{sw}_{(g_b,\mu_b)}(\mathcal{L})$. 
\begin{defi}
A solution $(b,A_b,\psi_b)\in\mathcal C$ is irreducible if $\psi_b\not\equiv0$ on $M_b$, and reducible otherwise.
\begin{itemize}
\item The family moduli space is defined as
$\mathcal{M}^{\mathcal{L}}_{(g,\mu)}=\bigcup_{b\in B}\mathfrak{sw}_{(g_b,\mu_b)}(\mathcal{L})/\mathcal{G}_b$.
\item Let $\mathcal W\mathcal A (\mathcal{L})\subset \Gamma$ denote the wall-crossing locus for $\mathcal{L}$, where $(g, \mu)\in \mathcal W\mathcal A(\mathcal{L})$ if $\mathfrak{sw}_{(g_b,\mu_b)}(\mathcal L)$ contains a reducible solution for some $b\in B$.

\item Let $\Gamma^*(\mathcal{L})=\Gamma \backslash \mathcal W\mathcal A (\mathcal{L})$. 
A path-connected component of $\Gamma^*(\mathcal{L})$ is called an $\mathcal{L}$-chamber. 
\end{itemize}
\end{defi}
Suppose that $B$ is compact. For a generic parameter family $\mathfrak{p}=(g, \mu)\in \Gamma\backslash\mathcal W\mathcal A (\mathcal{L})$, $\mathcal{M}^{\mathcal{L}}_{\mathfrak{p}}$ is a compact smooth manifold of dimension
\begin{equation}
d(\mathcal L):=\dim B+\frac14 \bigl(c_1(L_b)^2-2\chi(M)-3\sigma(M)\bigr),
\end{equation}
with its boundary lying over $\partial B$ if $\partial B\ne \emptyset$. A homology orientation of $M$ is an orientation of
the determinant line of $H^1(M;\mathbb{R})\oplus H^2_+(M;\mathbb{R})$. When $B$ is simply connected, a homology orientation of $M$, together with an orientation of $B$, determines an orientation of the family moduli space $\mathcal{M}^{\mathcal{L}}_{\mathfrak{p}}$. For the integer-valued invariants used below, the line bundle over $B$ corresponding to homology-orientation is orientable and we choose an orientation of it.
For generic parameter families $\mathfrak{p},\mathfrak{p}$ is in the same $\mathcal{L}$-chamber,  
$\mathcal{M}^{\mathcal{L}}_{\mathfrak{p}}$ and $\mathcal{M}^{\mathcal{L}}_{\mathfrak{p}'}$ are cobordant as smooth closed, oriented manifolds.

Assume that $B$ is compact and $d(\mathcal L)=0$. For a generic parameter family $\mathfrak{p}=(g,\mu)\in\Gamma^*(\mathcal L)$ with $\mathcal{M}^{\mathcal{L}}_{(g_b,\mu_b)}=\emptyset$ for each $b\in \partial B$, we define 
$$\FSW(\mathcal{X}/B,\mathcal{L};\mathfrak{p})=\#\mathcal M^{\mathcal L}_{\mathfrak p}.$$
\begin{defi}\label{defi: FSW inariant on a chamber}
Suppose that $B$ is closed, $b^+(M)\geq 1$, and $d(\mathcal L)=0$. The family Seiberg--Witten invariant $\FSW(\mathcal{X}/B,\mathcal{L}, c)\in \mathbb Z$ in an $\mathcal{L}$-chamber $c$ is defined as  $\FSW(\mathcal{X}/B,\mathcal{L};\mathfrak{p})$
where $\mathfrak{p}$ is generic in $c$.  
\end{defi}
\subsection{Family Seiberg--Witten invariant on $\pi_1\Diff(M)$}
In this section, we focus on family Seiberg--Witten theory of $\mathcal{X}/B$ when $B$ is simply connected. In this case, the positive cones $\{a\in H^2(M_b;\mathbb R)|a^2>0\}$ form a fiber bundle $p:\mathbf{K}_B(M)\rightarrow B$ over $B$, which can be identified with $pr_1:B\times \mathbf{K}(M)\rightarrow B$, where
\begin{equation}
\mathbf K(M):=\{a\in H^2(M;\mathbb{R})|a^2>0\}
\end{equation}
is the positive cone of $M$. 

On each fiber $M_b$, let $H^+_{g_b}$ denote the $L^2$-orthogonal
projection onto the self-dual harmonic $2$-forms. We identify these
forms with their cohomology classes and apply $H^+_{g_b}$ to classes
in $H^2(M_b;\mathbb R)$ via their harmonic representatives.

For $a_0\in\mathbf K(M)$, set
\[
\mathbf K_{a_0}(M):=\{a\in\mathbf K(M)\mid a\cdot a_0>0\}.
\]

\begin{lem}[\cite{Lin2022,MunozEchanez25,DuLi2026I}]
\label{lem: standard parameter space}
The $\mathcal L$-chamber of $\mathfrak p=(g,\mu)\in\Gamma^*(\mathcal L)$
is determined by the homotopy class of its period map
\[
\operatorname{Pr}_{\mathcal L,\mathfrak p}\colon B\longrightarrow\mathbf K(M),
\qquad
b\longmapsto H^+_{g_b}(\mu_b)+2\pi H^+_{g_b}(c_1(L_b)).
\]
If the image lies in $\mathbf K_{a_0}(M)$, then the period map is
homotopic in $\mathbf K(M)$ to the constant map at $a_0$.
When $b^+(M)>1$, all constant maps determine the same chamber,
called the canonical chamber.
\end{lem}
When $b^+(M)>1$, the canonical chamber is the chamber corresponding to a constant map to $\mathbf{K}(M)$. When $b^+(M)=1$, a chamber of $\Gamma^*(\mathcal{L})$ is determined by the sign of
$Pr_{\mathcal L,\mathfrak p}(b)\cdot a_0$,
where $a_0$ is a specified positive class.

\begin{defi}\label{defi: FSW}
When $b^+(M)>1$ and the parameter family $\mathfrak{p}$ is contained in the canonical chamber $c_0$ of $\Gamma^*({\mathcal{L}})$, we define $\FSW(\mathcal{X}/B,\mathcal{L})$ to be $\FSW(\mathcal{X}/B,\mathcal{L}, c_0)$.
\end{defi}
Let $f=\{f_t|t\in S^1\}$ be a smooth based loop in $\Diff_0(M)$. Using $f$ as a clutching function, there is a smooth fiber bundle
\begin{equation}\label{equa: clutching family of loop of symp morphism}
\pi_f:E_f=(D^2_+\times M)\cup_f(D^2_-\times M)
\longrightarrow S^2,
\qquad
(t,x)_+\sim(t,f_t(x))_-.
\end{equation}
Equivalently, we may write $S^2=D^2/\partial D^2$ and
\[
E_f=\bigl((D^2\times M)\sqcup M\bigr)/{\sim},
\qquad (t,x)\sim f_t(x) \quad (t\in\partial D^2),
\]
where the second copy of $M$ is the fiber over $x_0=[\partial D^2]$. Let $h:D^2\to D^2$ is a reparametrization equal
to the identity near the origin and $h(rt)=t$ for $r$ near $1$, let $q:D^2\to S^2$ be the standard radial quotient map and set
$\Pi=q\circ h$.
Then $\Pi$ has degree one and equals $x_0$ near $\partial D^2$.
The maps $\Psi_b:M\to E_{f,\Pi(b)}, x\mapsto \bigl(h(b),x\bigr)$,
smoothly trivialize $\mathcal X=\Pi^*E_f$.
On the boundary, $\Psi_t(x)=f_t(x)$.

The $\spinc$ structure $\mathfrak s$ on $M$ naturally corresponds to a family $\spinc$ structure $\mathcal{L}$ on $M\times D^2_+$. 

\begin{assum}\label{assum: extension of spinc structure}
$\mathcal{L}$ extends to a family $\spinc$
structure $\mathcal L^f$ on $E_f$.
\end{assum}
\begin{lem}\label{lem: extension of spinc structure-Delta_f evalulation}
If $\chi(M)\ne 0$, a $\spinc$ structure $\mathfrak{s}$ extends to a family $\spinc$ structure on $E_f$ whenever one of the following conditions holds:
\begin{enumerate}
\item there is $a\in H^2(M;\mathbb{Z})$ such that $a\wedge: H^1(M;\mathbb{Q})\rightarrow H^3(M;\mathbb{Q})$ is injective, 
\item $\Delta_f:H^3(M;\mathbb{Z})\rightarrow H^2(M;\mathbb{Z})$ is trivial.
\end{enumerate}
\end{lem}
\begin{proof}

Let $p:S^1\times M\to M$ be the projection and let
$u\in H^1(S^1;\mathbb Z)$ be the positive generator.
For each $q\in\{0,1,2,3,4\}$, the diffeomorphism $G_f(t,x)=(t,f_t(x))$ defines a homomorphism
$\Delta_f:H^q(M;\mathbb Z)\to H^{q-1}(M;\mathbb Z)$ by  %
$$G_f^*p^*a=p^*a+u\wedge p^*\Delta_f(a),$$
where $u$ is a specified generator of 
$H^1(S^1;\mathbb{Z})$.

Let $\mathcal{L}^\pm$ be product $\spinc$ structures on $\mathbb D^2_{\pm}$ induced by $\mathfrak{s}$. After the identification by $df_t$, the restriction of $\mathcal{L}^\pm$ on the overlap of $\mathbb D^2_{\pm}$ differ by a line bundle $L$ with
$c_1(L)=u\cup\alpha$ for some $\alpha\in H^1(M;\mathbb Z)$.
Their first Chern classes differ by
$u\cup\Delta_f(c_1(\mathfrak s))=2u\cup\alpha$.
Since $H^1(M;\mathbb Z)$ is torsion-free, we can glue the $\spinc$ structures by $\{df_t\}$ if and only if $\Delta_f(c_1(\mathfrak s))=0$. Since $H^1(M;\mathbb Z)$ is torsion-free, it suffices to prove that $\Delta_f$ vanishes on $H^2(M;\mathbb Q)$. 

Now we discuss some further properties of $\Delta_f$. For $a\in H^r(M;\mathbb{Q})$, $b\in H^s(M;\mathbb{Q})$, we have
$$ G_f^*p^*(a\wedge b)=p^*(a\wedge b)+u\wedge p^*\Delta_f(a\wedge b)=\bigl(p^*(a)+u\wedge p^*\Delta_f(a)\bigr)\wedge \bigl( p^*( b)+u\wedge p^*\Delta_f( b)\bigr),$$
Thus
$$\Delta_f(a\wedge b)=\Delta_f(a)\wedge b
+(-1)^r a\wedge\Delta_f(b).$$

Since the derivatives $df_t$ give an isomorphism $p^*TM\cong G_f^*p^*TM$,
$$p^*e(TM)=G_f^*p^*e(TM)=p^*e(TM)+u\wedge p^*\Delta_f(e(TM)),$$
so $\Delta_f(e(TM))=0$.
When $\chi(M)\ne 0$, we have $\Delta_f(\mu)=0$ over $\mathbb{Q}$ for the orientation class $\mu$ since $e(TM)=\chi(M)\mu$.

For the first item, we denote the image of $a$ in $H^2(M,\mathbb{Q})$ by $\bar a$. %
Since $\bar a^2=\langle a\cup a,[M]\rangle\mu$ and $\Delta_f(\mu)=0$, $$0=\Delta_f(\bar a^2)=2\bar a\wedge\Delta_f(\bar a).$$
Since $a\wedge$ is injective, $\Delta_f(\bar a)=0$. Given any $b\in H^2(M;\mathbb{Q})$, we have $$\Delta_f(\bar a\wedge b)=\bar a\wedge \Delta_f(b)+\Delta_f(\bar a)\wedge b=0.$$
Since $\bar a\wedge $ is injective and $\Delta_f(\bar a)=0$, $\Delta_f(b)=0$ and the $\spinc$ structure is extendable.

For the second item, take $a\in H^2(M;\mathbb Q)$ and
$b\in H^3(M;\mathbb Q)$. Since $a\wedge b=0$ and
$\Delta_f(b)=0$, we get 
$$\Delta_f(a)\wedge b=\Delta_f(a)\wedge b+a\wedge\Delta_f(b)=\Delta_f(a\wedge b)=0$$
for any $b\in H^3(M;\mathbb{Q})$. Hence $\Delta_f(a)=0$ by Poincar\'e duality.
\end{proof}
\begin{cor}
Assumption \ref{assum: extension of spinc structure} holds for any loop $f=\{f_t|t\in S^1\}$ of diffeomorphisms if 
\begin{enumerate}
\item $b_1(M)=0$, or
\item $\chi(M)\ne 0$ and
\begin{enumerate}
    \item $M$ is an aspherical manifold or a blowup of one, or
    \item $M$ admits a K\"ahler structure.
\end{enumerate}
\end{enumerate}
\end{cor}
\begin{proof}
If $b_1(M)=0$, then $\Delta_f(c_1(\mathfrak s))\in H^1(M;\mathbb Z)=0$, so the $\spinc$ structures extend to $E_f$. 

If $\omega$ is a K\"ahler type form on $M$, then $[\omega]\wedge: H^1(M;\mathbb{R})\rightarrow H^3(M;\mathbb{R})$ is injective, and for a rational class $a'$ sufficiently close to $[\omega]$, $a'\wedge$ is also injective, and a multiple of $a'$ satisfies the first condition in Lemma \ref{lem: extension of spinc structure-Delta_f evalulation}.

Write $M=N\#k\overline{\mathbb{CP}}^2$ with $N$ aspherical, and let $c:M\to N$ be the blowdown map and $p:S^1\times M\to M$ the projection. Fix $x_0\in M$. By [Theorem~3-1, \cite{Gottlieb1969}],
the first evaluation group of $M$ is trivial when $\chi(M)\ne0$, and the evaluation loop $t\mapsto f_t(x_0)$ is null-homotopic. 

Consider the maps $c\circ p\circ G_f$ and $c\circ p$ from $S^1\times M$ to $N$. Their restrictions to $\{0\}\times M$ coincide, while their restrictions to $S^1\times\{x_0\}$ are homotopic by the preceding observation. Since
\[
\pi_1(S^1\times M)\cong\mathbb Z\times\pi_1(M),
\]
the two maps induce the same homomorphism on $\pi_1$. Since $N$ is an Eilenberg–MacLane space $K(\pi,1)$ for $\pi=\pi_1(N)$, $c\circ p\circ G_f$ and $c\circ p$ are homotopic to each other. Consequently, by the definition of $\Delta_f$,
\[
p^*c^*a=G_f^*p^*c^*a
=p^*c^*a+u\cup p^*\Delta_f(c^*a)
\]
for every $a\in H^3(N;\mathbb Z)$. Thus $u\cup p^*\Delta_f(c^*a)=0$.
By the K\"unneth decomposition
\[
H^3(S^1\times M;\mathbb Z)
\cong H^3(M;\mathbb Z)\oplus
\bigl(u\cup H^2(M;\mathbb Z)\bigr),
\]
we obtain that $\Delta_f(c^*a)=0$.
Since $c^*:H^3(N;\mathbb Z)\to H^3(M;\mathbb Z)$
is an isomorphism, it follows that $\Delta_f|_{H^3(M;\mathbb Z)}=0$.
\end{proof}
Fix a fiber $\spinc$ structure $\mathfrak s$ with
$d(\mathfrak{s})=-2$, a class $[f]\in\pi_1\Diff_0(M)$, and an extension
$\mathcal L^f$ of $\mathfrak{s}$ over $E_f$. Choose a constant chamber $c$, with $c=c_0$ when $b^+(M)>1$. We define
\begin{equation}\label{eq:FSW-loop-diffeomorphisms}
\FSW_{\mathcal L^f}([f],c)
:=\FSW(E_f/S^2,\mathcal{L}^f,c).
\end{equation}
\begin{lem}\label{lem: property of FSW of pi_1Diff}[\cite{Lin2022}]
Different extensions of $\mathfrak s$ over a given $E_f$ give the same zero-dimensional count of $\FSW_{\mathcal L^f}([f],c)$. If $\mathfrak s$ extends over $E_f$ for every based loop $f$ in $\Diff_0(M)$, then $\FSW_{\mathfrak s}([f],c):=\FSW_{\mathcal L^f}([f],c)$ defines a homomorphism
\begin{equation}\label{equa: invariant of pi_1Diff}
\FSW_{\mathfrak s}(\,\cdot\,,c):\pi_1\Diff_0(M)\longrightarrow\mathbb Z.
\end{equation}
\end{lem}
When $b^+(M)>1$, we simply write it as $\FSW_{\mathfrak s}([f])$. And for simplicity of writing, we'll write $\mathcal
L$ for $\mathcal L^f$.

\subsection{Seiberg--Witten equation on symplectic manifolds and the Kronheimer invariant}\label{subsec: Q invariant}
Now we begin to discuss some properties of Seiberg--Witten equations for symplectic 4-manifolds. Let $(M,\omega)$ be a closed connected oriented symplectic $4$-manifold. 
There is a natural homology orientation of $(M,\omega)$, called the symplectic homology orientation.

Let $(\omega,g,J)$ be an almost K\"ahler $3$-tuple, where $J$ is compatible with $\omega$ and $g=\omega(\cdot,J\cdot)$. The symplectic structure $\omega$ determines a canonical $\spinc$-structure $\mathfrak{s}_\omega$, and for any $\epsilon\in H^2(M;\mathbb Z)$, we have 
a $\spinc$ structure $\mathfrak{s}_\epsilon=\mathfrak{s}_\omega\otimes L_\epsilon$, where $c_1(L_\epsilon)=\epsilon$. Put $K=K_\omega=-c_1(TM,\omega)$, so
$c_1(\mathfrak s_\epsilon)=-K+2\epsilon$. The formal real dimension of the Seiberg--Witten moduli space is  
\begin{equation}\label{equa: formal dimension formula}
d(\mathfrak{s}_\epsilon)=\langle \epsilon, \epsilon\rangle - \langle K,\epsilon \rangle. 
\end{equation}
Let $\epsilon\in H^2(M;\mathbb{Z})$ be a class such that $\langle\omega,\epsilon\rangle\le 0$ and $\epsilon^2-\langle K,\epsilon\rangle=-2$. Let $\mathcal S_\omega$ be the space of symplectic forms isotopic to $\omega$, i.e. the path component of $\omega$ in the space of symplectic forms representing $[\omega]$. Let $\alpha\in\pi_1(\mathcal S_\omega,\omega)$ and let $\ell=\{\omega_t|t\in S^1\}$ be a representative of $\alpha$. Then we choose a smooth $S^1$ family of almost complex structures $\{J_t|t\in S^1\}$ fiberwise compatible with elements of $\ell$ and get a family of almost K\"ahler metrics $\{g_t=\omega_t(\cdot,J_t\cdot)|t\in S^1\}$. Following Taubes \cite{Taubes1994}\cite{Taubes1995}, let $A_{0,t}$ be the canonical connection associated to $(\omega_t,J_t)$. Define
\begin{equation}\label{equa: standard parameters}
\mu(t,\rho):=-iF^+_{A_{0,t}}-\rho\omega_t, \quad \mathfrak{T}_\rho:(\omega_t,J_t)\mapsto(g_t,\mu(t,\rho)).
\end{equation}
This defines a loop $\gamma$ in $\Gamma$, the parameter space of Seiberg--Witten equations on $M$. By \cite{MunozEchanez25}\cite{DuLi2026I}, $\gamma:=\{\mathfrak{T}_\rho(\omega_t,J_t)|t\in S^1\}$ is contained in the contractible space 
\begin{equation}
\Gamma^*(\mathfrak{s}_\epsilon,[\omega]):=\{(g,\mu)\in\Gamma|\langle H^+_{g}(\mu)+2\pi H^+_{g}(c_1(\mathfrak s_\epsilon)), [\omega]\rangle<0\}
\end{equation}
when $\rho$ is large enough. By Taubes' SW$\Rightarrow$Gr [Theorem $1.3$, \cite{Taubes1996}], we have
\begin{lem}\label{lem: a subgroup of H_1(Gamma-Delta_s)}
Suppose $\epsilon \ne 0$ and $\langle [\omega], \epsilon\rangle \leq 0$. Then the corresponding moduli space $\mathcal{M}^{\mathfrak{s}_\epsilon}_{g_t,\mu({t, \rho})}$ is empty for each $t\in\partial\mathbb{D}^2$ when $\rho$ is sufficiently large. %
\end{lem}
Choose a disk family $\{g_b|b\in\mathbb{D}^2\}$ of Riemannian metrics extending $\{g_t|t\in S^1\}$ and a family of real $2$-forms $\{\mu_b|b\in\mathbb{D}^2\}$ on $M$ such that $\mu_b$ is $g_b$-self-dual, $\mu_b=\mu(t,\rho)$ when $b=t\in\partial\mathbb D^2$, and $(g_b,\mu_b)\in \Gamma^*(\mathfrak{s}_\epsilon,[\omega])$ for each $b\in \mathbb{D}^2$. If a parameter family $\mathfrak{p}=(g,\mu):=\{(g_b,\mu_b)|b\in \mathbb{D}^2\}$ satisfies the conditions above, we call it an admissible extension of $\gamma$ \cite{Smirnov2023}.

Let $\mathcal{L}_\epsilon$ be a family $\spinc$ structure of $\T(\mathcal{X}/\mathbb{D}^2)$ such that $\mathcal{L}_\epsilon|_{\{b\}\times M}$ is isomorphic to $\mathfrak{s}_\epsilon$. We regard $\{g_b|b\in\mathbb{D}^2\}$ as a family of fiberwise metrics on the trivial bundle $\mathcal X=M\times \mathbb D^2$, and identify $\mathfrak{p}$ with a family of parameters on $\mathcal{X}/\mathbb{D}^2$. Since $d(\mathfrak{s}_\epsilon)+\dim(\mathbb{D}^2)=0$, for a generic family $\mathfrak{p}$, we can define the relative family Seiberg--Witten invariant
$$Q_\epsilon(\ell)=\FSW(M,\mathfrak{s}_\epsilon,\mathfrak{p}):=\#\mathcal{M}^{\mathcal{L}_\epsilon}_{\mathfrak{p}}\in \mathbb{Z}.$$
The homology orientation of $M$ determined by $\omega$, together with the standard orientation of $\mathbb{D}^2$, it determines an orientation of $\mathcal{M}^{\mathcal{L}_\epsilon}_{\mathfrak{p}}$.
\begin{defi}
For $\alpha\in \pi_1(\mathcal{S}_\omega,\omega)$, we set the Kronheimer invariant 
$Q_\epsilon(\alpha)=Q_\epsilon(\ell)$.
\end{defi}

\begin{defi}\label{defi: homological simple in dim 4}
Let $D=\{\omega_b|b\in\mathbb{D}^2\}$ be a smooth family of symplectic forms such that $\partial D\subset \mathcal{S}_\omega$. We say $D$ is $\omega$-admissible if 
\begin{equation}\label{equa: homological simple}
 \langle [\omega_b],[\omega]\rangle>0,\qquad \forall b\in \mathbb{D}^2.
\end{equation}
\end{defi}

\begin{lem}
\label{lem: admissible symplectic extension}[\cite{DuLi2026I}\cite{Kronheimer1998}]
Let $\ell=\{\omega_t|t\in S^1\} \subset \mathcal{S}_\omega$ be a based loop of symplectic forms, and suppose that $\ell$ bounds an $\omega$-admissible symplectic disk family $D=\{\omega_b|b\in \mathbb{D}^2\}$. Let $\{J_b|b\in\mathbb{D}^2\}$ be an almost complex family such that $J_b$ is compatible with $\omega_b$. Set $\mathfrak{p}_\rho=\{\mathfrak{T}_\rho(\omega_b,J_b)|b\in \mathbb{D}^2\}$. After a small perturbation of $\mathfrak p_\rho$ relative to $\partial\mathbb D^2$, if necessary,
\begin{itemize}
\item $\FSW(M,\mathfrak s_\epsilon,\mathfrak p_\rho)=Q_\epsilon([\ell])$ for sufficiently large $\rho$.
\item $Q_\epsilon$ is independent of the choices of admissible extensions,  
and $Q_\epsilon$  
defines a homomorphism from $\pi_1(\mathcal S_{\omega},\omega)$ to $\mathbb{Z}$.
\end{itemize}
\end{lem}

\subsubsection{Kronheimer's invariants on manifolds with boundary}
\label{subsec:relative-kronheimer}
In this section, we set $(W,\omega)$ to be a compact connected symplectic four-manifold with convex boundary $(Y,\xi)$. 
Let $\mathcal S_{\omega,\partial}$ be the component of $\omega$ among symplectic forms $\omega'$ such that $\omega'|_U=\omega|_U$ and $[\omega'-\omega]=0\in H^2(W,U;\mathbb R)$ for some collar $U$ of $Y$. By the construction in [proof of Theorem~3.2.2 and
Remark~3.2.3, \cite{Doerner2014}], a based loop or based homotopy in $\mathcal{S}_{\omega,\partial}$ may be
deformed, fixing the basepoint, to agree with $\omega$ on a common collar of $Y$. We recall Kronheimer's invariant for $\mathcal{S}_{\omega,\partial}$
following [\S3.1, \cite{MunozEchanez25}], based on the Seiberg--Witten
theory of \cite{KronheimerMrowka1997} and \cite{Kronheimer1998}.

Let $e\in H^2(W,Y;\mathbb Z)$ be a class satisfying
\begin{equation}\label{eq:relative-kronheimer-class}
  [\omega]\cdot e\leq 0,
  \qquad
  d(e):=e^2-K_\omega\cdot e=-2,
\end{equation}
where $K_\omega=-c_1(TW,\omega)$. The canonical $\spinc$ structure
$\mathfrak s_\omega$ restricts to the
$\spinc$ structure $\mathfrak s_\xi$ on $Y$. For a Hermitian line bundle $L_e$ with a fixed trivialization
near $Y$ representing the relative class $e$, we set $\mathfrak s_e=\mathfrak s_\omega\otimes L_e$. In other words, we fix an isomorphism between $\mathfrak s_e|_Y$ and $\mathfrak s_\xi$ along $Y$.

Fix a collar $U(Y)$ of $Y$ and a Liouville vector field $V$ on $U(Y)$ pointing outwards along $Y$, such that $\alpha=(\iota_V\omega)|_Y$ is a contact $1$-form of $(Y,\xi)$. Let
\[
  (\widehat W,\widehat\omega)
  =
  (W,\omega)\cup_Y
  \bigl([1,\infty)\times Y,d(s\alpha)\bigr)
\]
be the symplectic completion of $(W,\omega)$. All the $\spinc$ structures extend canonically
over $\widehat W$. Choose a conical metric $g_\infty$ on the end compatible with $\widehat\omega$, and extend it to an almost K\"ahler metric $g_{\widehat W}$ on $\widehat{W}$.
Let $(A_\infty,\Phi_\infty)$ be the canonical
configuration of $\mathfrak{s}_\omega$ on $\widehat W$, associated with
$(\widehat\omega,g_{\widehat W})$, as in
[Definition 2.2, \cite{KronheimerMrowka1997}]. %

Let $\mathcal P_e$ be the space of quadruples $(g,\mu,A_0,\Phi_0)$, where $g=g_\infty$ on the end, $\mu$ is a real-valued $g$-self-dual $2$-form in the exponentially decaying perturbation space of [\S2(iii), equation~(7), \cite{KronheimerMrowka1997}], and $(A_0,\Phi_0)$ is a reference configuration in $\mathfrak s_e$ agreeing with $(A_\infty,\Phi_\infty)$ on the end.
For each $\rho\ge 1$, the corresponding Seiberg--Witten equations are
\begin{equation}\label{equa: sw equations in relative case}
\begin{cases}
F^+_A-\rho\sigma(\Phi)
=F^+_{A_0}-\rho\sigma(\Phi_0)+i\mu,\\
D_A\Phi=0.
\end{cases}
\end{equation}
with $A-A_0\in L^2_k$ and
$\Phi-\Phi_0\in L^2_{k,A_0}$, for a sufficiently large
Sobolev index $k$. Let
$\mathcal G=\{u:\widehat W\to U(1)\mid u-1\in L^2_{k+1}\}$. The action $u\cdot(A,\Phi)=(A+2u^{-1}du,u^{-1}\Phi)$ preserves the solution sets of \eqref{equa: sw equations in relative case}.

For each fixed $\rho$, let $\mathcal M_{e,\rho}$ be the universal moduli space of gauge-equivalence classes of solutions of \eqref{equa: sw equations in relative case}, with projection 
\[ \pi_{e,\rho}:\mathcal M_{e,\rho}\longrightarrow\mathcal P_e,
\]
and we abbreviate these objects to $\mathcal M_e$ and $\pi_e$ when $\rho$ is fixed. With the standard Banach completions, $\pi_e$ is a proper Fredholm
map of index
\[  \operatorname{ind}(\pi_e)=d(e)=-2.
\]

We fix a homology orientation of $(W,\xi)$, which in the convention of [\S3.1.2, \cite{MunozEchanez25}], is an orientation of
\[
  H^1(W;\mathbb R)\oplus H^+(W;\mathbb R)
  \oplus H^1(Y;\mathbb R)\oplus\Lambda(Y,\xi).
\]
Here, $H^+(W;\mathbb R)$ is a maximal positive subspace of $\operatorname{im}(H^2(W,Y;\mathbb R)\to H^2(W;\mathbb R))$, and $\Lambda(Y,\xi)$ is the real determinant line of the linearization of the deformed Seiberg–Witten equations at $(A_0,\Phi_0)$ on the end with Atiyah--Patodi--Singer boundary condition on $\{1\}\times Y$.
For a fixed $\rho>0$, set
\[
\Sigma_e:=\Sigma_{e,\rho}:=\pi_{e,\rho}(\mathcal M_{e,\rho})\subset\mathcal P_e.
\]

We now introduce Kronheimer's invariant for manifolds with convex boundary. Let $\ell=\{\omega_t|t\in S^1\}$ be a smooth based loop in $\mathcal S_{\omega,\partial}$. By shrinking $U(Y)$ and deforming $\omega_t$ so that they become constant on $U(Y)$, take a smooth loop of $\omega_t$-compatible almost complex structures $J_t$ such that $\omega_t(\cdot,J_t\cdot)=g_{\widehat W}$ on $U(Y)$ and set $g_t=\omega_t(\cdot,J_t\cdot)$. We extend $(\omega_t,g_t)$ to the common end by $\widehat\omega$ and $g_\infty$, and write $(\widehat\omega_t,\widehat{g}_t)$ for the extensions, respectively. With the fixed trivialization of $L_e$ near $Y$, we identify
$\mathfrak s_e$ with the canonical $\spinc$ structure on the end.
Let $(A_{0,t},\Phi_{0,t})$ be a smooth loop of reference configurations
in $\mathfrak s_e$ which agree with $(A_\infty,\Phi_\infty)$ on the end. Let $(A_t^{\mathrm{can}},\Phi_t^{\mathrm{can}})$ be the canonical configuration of $(\widehat\omega_t,\widehat g_t)$ in its canonical $\spinc$ structure. The configurations agree on the end, and
$\sigma(\Phi_t^{\mathrm{can}})=\frac{i}{4}\widehat\omega_t$. Following Taubes \cite{Taubes1994,Taubes1995,Taubes1996}, Kronheimer-Mrowka \cite{KronheimerMrowka1997} and [Lemma $3.2$, \cite{MunozEchanez25}], the almost K\"ahler structures define the following data
\[
\begin{aligned}
i\mu(\rho,t)
&=\bigl(F_{A_t^{\mathrm{can}}}^+
-\rho\sigma(\Phi_t^{\mathrm{can}})\bigr)-\bigl(F_{A_{0,t}}^+
-\rho\sigma(\Phi_{0,t})\bigr)
,\\
\gamma_\rho(t)
&=(\widehat g_t,\mu(\rho,t),A_{0,t},\Phi_{0,t})\in\mathcal{P}_e.
\end{aligned}
\]
The $2$-forms $F_{A_t^{\mathrm{can}}}^+-F_{A_{0,t}}^+$ and $\rho(\sigma(\Phi_t^{\mathrm{can}})-\sigma(\Phi_{0,t}))$ both vanish on the common end for each $t$, so $\mu(\rho,t)$ is compactly supported. Substitution in \eqref{equa: sw equations in relative case} gives
\[
F_A^+-\rho\sigma(\Phi)
=F_{A_t^{\mathrm{can}}}^+-\frac{i\rho}{4}\widehat\omega_t.
\]
By the argument in
[\S4(ii), \cite{KronheimerMrowka1997}] (see also [Lemma $3.2$, \cite{MunozEchanez25}]), condition
\eqref{eq:relative-kronheimer-class} implies that $\gamma_\rho$ is contained in $\mathcal P_e\setminus\Sigma_{e,\rho}$ when $\rho$ is sufficiently large. For such a $\rho$, since $\mathcal P_e$ is contractible, there is a smooth
extension
\[
T:D^2\longrightarrow\mathcal P_e,
\qquad
T|_{\partial D^2}=\gamma_{\rho},
\]
transverse to $\pi_e$.
Since the reducible locus in $\mathcal{P}_e$ is empty, the parametrized moduli space
\[
\mathcal M^e_T
  :=
D^2\times_{\mathcal P_e}\mathcal M_e
  =
\bigl\{
(z,m)\in D^2\times\mathcal M_e|
T(z)=\pi_e(m)
  \bigr\}
\]
is a compact and orientable zero-dimensional manifold. Its orientation is determined by the homology orientation of $(W,\xi)$ and the standard orientation of $D^2$. We set
\begin{equation}\label{eq:relative-kronheimer-invariant}
  Q_e^\omega([\ell])
  :=
  \#\mathcal M^e_T
  \in\mathbb Z.
\end{equation}
As in
\cite[\S3.1.3--\S3.1.4]{MunozEchanez25}, this defines a homomorphism
\begin{equation}\label{equa: Kronheimer invariant in the case with boundary}
Q_e^{\omega}:
\pi_1\bigl(\mathcal S_{{\omega},\partial},\omega\bigr)
\longrightarrow\mathbb Z.
\end{equation}
\section{Proof of the main results}

\subsection{A winding number from Seiberg--Witten theory}\label{subsec: winding number from FSW}

Recall the notation in Section~\ref{subsec: local calculation for hirzebruch surface}. Here $X=\mathcal X_1$ is a fiber of the deformation family $\mathcal{X}$ of rational ruled surfaces, $\theta$ is a symplectic form on $X$, and $S^+$ is a symplectic sphere in $(X,\theta)$ with self-intersection $2$. $F:\mathcal X\to X\times\Delta$ is the smooth trivialization, with fiber maps $F_b:\mathcal X_b\to X$. The curve $S^-_0\subset\mathcal X_0$ is the rational curve with self-intersection $-2$, and $[S^-]=(F_0)_*[S^-_0]$. 

Let $(M,\omega)$ be a closed symplectic $4$-manifold, and let $C\subset M$ be a symplectic sphere of self-intersection $-2$. 
Following \cite{Usher2006}\cite{LiUsher2006}, we use
the symplectic structures on the ruled surface $X$ to deform $\omega$ near $C$ to a symplectic form $\eta$ with $\int_C\eta=0$.

Let $f=\{f_t|t\in S^1\}$ be a loop of symplectomorphisms in $\Symp(M,\omega)$, and let $\pi_f:E_f\rightarrow S^2$ be the corresponding smooth family of $4$-manifolds as in \eqref{equa: clutching family of loop of symp morphism}. Let $x_0\in S^2\cong D^2/\partial D^2$ be the base point, and identify $\pi_f^{-1}(x_0)$ with $M$. Put $M_z=\pi_f^{-1}(z)$. The vector spaces $H^2(M_z;\mathbb{R})$ form a trivial vector bundle over $S^2$ since $S^2$ is simply connected. We identify it with $H^2(M;\mathbb{R})\times S^2$.

Since $f$ is a loop in $\Symp(M,\omega)$,  $E_f$ admits a smooth fibrewise symplectic family
$\Omega=\{\omega_z|z\in S^2\}$ with constant class $[\omega]$ under this cohomology identification. Let $D\subset S^2$ be a disk with $x_0\in\operatorname{Int}(D)$
and identify $(D,x_0)$ with $(D^2,0)$.
Fix a symplectic trivialization over $D$, written as
\begin{equation}\label{equa: trivialization G}
G_z:M_z\longrightarrow M,\quad G_z^*\omega=\omega_z,
\quad \text{ such that }G_{x_0}=\mathrm{id}.
\end{equation}
Choose a standard tubular neighborhood $\widehat V_C$ of $C$ and identify it symplectically with a disk bundle in the round Hermitian
model on $\mathcal O_{\mathbb{CP}^1}(-2)$, equipped with its standard rotation and with the zero section of area $\int_C\omega$. By \cite{Lerman1995}, its K\"ahler cut compactification $(X,J_0,\theta^C)$ is a K\"ahler structure on the Hirzebruch surface $\mathbb F_2$. %
We set $\kappa=[\theta^C]$ as in \eqref{eq: ruled Kahler cone formula}. %
Applying symplectic cut to $\overline{M\backslash\widehat V_C}$, we obtain a symplectic manifold diffeomorphic to $M$ and a symplectic form $\omega'$ on it. Reversing the symplectic cut, by taking the symplectic sum of $(M,\omega')$ and $(X,\theta^C)$ along the cut divisors, recovers $(M,\omega)$ up to symplectomorphism \cite{Lerman1995}\cite{McduffSymington1996}.

Write $S^-$ for the retained zero section and $S^+$ for the cut divisor, and set $A:=\int_C\omega>0$.  Use the Hermitian model above, so that $\theta^C|_{S^+}$ pulls back to $a\sigma$, where $a=\int_{S^+}\theta^C$. Multiply the local form $\Omega_N$ and its primitive $\lambda$ by $a$, retaining the notation of Lemma~\ref{lem: gluing of symp family on Delta}. Then
\[
\bigl((\iota_1^{-1})^*\Omega_N\bigr)|_{S^+}=\theta^C|_{S^+}.
\]
Let $F_r$ be a fiber of the ruling and put $r=\int_{F_r}\theta^C>0$. Then 
\[
[S^+]=[S^-]+2[F_r],\qquad
\int_{S^-}\theta^{C}=A,\qquad
\int_{S^+}\theta^{C}=A+2r.
\]

Recall the complex structures $J_b$ on $X$ in Section~\ref{subsec: local calculation for hirzebruch surface}.
After shrinking and
reparametrizing the disk family, $\theta^C$ tames $J_b$ for each $b\in\Delta$. Set $\theta'_b=\theta^C$ for every $b\in\Delta$ and apply the gluing step in the proof of Lemma~\ref{lem: gluing of symp family on Delta}. As a result, we obtain a constant family
\[
\theta_b=\theta:=\theta^C+d\zeta,\qquad [\theta]=\kappa=[\theta^C],
\]
where $\zeta$ is a $1$-form supported in $\iota_1(D_\rho(N))$ and vanishes along $S^+$. For each $b\in\Delta$, $\theta$ tames $J_b$ and equals the fixed local model near $U^+=\iota_1(D_{r_0}(N))$. For the remainder of this section, $f_X$ denotes the loop of symplectomorphisms obtained from Lemma~\ref{lem: a loop of symplectomorphism on X}.

Set $\theta^s=\theta^C+s\,d\zeta$. This is a path of isotopic symplectic forms which tame $J_1$ with constant restriction to $S^+$. Therefore, there is a diffeomorphism
\[
\Psi:(X,\theta^C)\xrightarrow{\cong}(X,\theta),
\qquad \Psi|_{S^+}=id,\qquad \Psi^*\theta=\theta^C
\]
which is smoothly isotopic to identity. Applying the construction in Lemma~\ref{lem: generalized negative inflation in rational surface} to $\theta$,
we get a $J_1$-taming symplectic form $\tilde\theta$ on $X$ such that
\begin{enumerate}
\item\label{item: area control} $\langle\tilde\theta,[S^-]\rangle=0$,
\item\label{item: trivial near infinity} $\tilde\theta=\theta$ near $U^+$. In particular, $\int_{S^+}\tilde\theta=\int_{S^+}\theta^{C}$.
\end{enumerate}

Use the same $V=X\setminus\operatorname{Int}(U^+)$ and $P=\partial V$ as in Definition~\ref{defi: isotopies between tau_C, tau_Y to id}. By the inverse of symplectic cut, we obtain an embedding $\jmath:(X\setminus S^+,\theta^C)\hookrightarrow(\widehat V_C,\omega)$. Set
\[
V^C:=\Psi^{-1}(V),\qquad V_C:=\jmath(V^C),\qquad
j:=\Psi\circ\jmath^{-1}|_{V_C}.
\]
Choose $\mathcal N(C)\Subset\operatorname{Int}(V_C)$ containing the support
of $j^*(\tilde\theta-\theta)$, and set
\[
\eta=\begin{cases}j^*\tilde\theta,&\text{on }V_C,\\
\omega,&\text{on }M\setminus \mathcal{N}(C),\end{cases}
\qquad \gamma_s=(1-s)\omega+s\eta\quad(0\le s\le1).
\]

Both $\theta$ and $\tilde\theta$ tame $J_1$, and
$\gamma_s|_{V_C}=j^*((1-s)\theta+s\tilde\theta)$, so $\gamma_s$
is symplectic on $V_C$. Since every $\gamma_s$ coincides with $\omega$ on the complement of $\mathcal N(C)$, they define a smooth symplectic path from $\omega$ to $\eta$ relative to $M\setminus\mathcal N(C)$. In particular, $\omega$ and $\eta$ are homotopic and $K_\eta=K_\omega$. Set $\epsilon=\PD[C]$. Since $\eta-\omega$ is supported in $\mathcal{N}(C)\subset V_C$, $[\eta]-[\omega]\in\mathbb R\epsilon$. Since $\Psi$ is isotopic to the identity, we have
$j_*[C]=\Psi_*[S^-]=[S^-]$. By evaluating on $C$, we have
\begin{equation}\label{equa: basic properties of eta, omega}
[\eta]=[\omega]+\frac A2\epsilon,\qquad
[\gamma_s]=[\omega]+\frac{sA}{2}\epsilon,\qquad
[\eta]\cdot\epsilon=0.
\end{equation}

\begin{lem}\label{lem: local replacement of symp forms}
There is a smooth family of symplectic forms $\{\eta'_z|z\in D\}$ on $M$ such that 
\begin{enumerate}
\item $\eta'_z|_{M\backslash\mathcal{N}(C)}=\omega|_{M\backslash\mathcal{N}(C)}$,
\item $\eta'_z=\omega$ for each $z$ near $\partial D$,
\item $\eta'_z=\eta$ near $x_0$.
\end{enumerate}
\end{lem}
\begin{proof}
Let $\chi:D\to[0,1]$ be a smooth function equal to $0$ near
$\partial D$ and to $1$ near $x_0$. Define
\[
\eta'_z=\gamma_{\chi(z)},\quad z\in D.
\]
All three assertions follow from the properties of the path $\gamma_s$.
\end{proof}
Set $P=\partial V_C$ and $\eta_V=\eta|_{V_C}$.
Since $\eta=\omega$ on a neighborhood of $P$, $(V_C,\eta_V)$ and $(V_C,\omega|_{V_C})$ both admit the same convex contact boundary $(P,\xi)$. 

Let $G_z$ be as in \eqref{equa: trivialization G}. By Lemma \ref{lem: local replacement of symp forms}, we can replace $\Omega$ by a smooth family of symplectic forms \begin{equation}
\Omega':=\{\omega'_z\in \Omega^2(M_z;\mathbb{R})|z\in S^2=\mathbb{D}^2/\partial\mathbb{D}^2\}
\end{equation} such that 
\begin{enumerate}
\item $\omega'_z=G_z^*\eta'_z$ for $z\in D$,
\item $\omega'_z=\omega_z$ for $z\in S^2\backslash D$.
\end{enumerate}
On $(X,\theta^C)$ and $\widehat V_C$, we will denote both the loops of symplectomorphisms $\Psi^{-1}\circ h_t\circ \Psi$ and $j^{-1}\circ h_t\circ j$ by $h_t$. Now let $H_W^{(n)}$ be an isotopy from $\tau_P$ to identity in $\Symp(W,\omega|_W;P)$, set $f=F(C,n,h,H_W^{(n)})$, and set
\begin{equation}\label{equa: loops determined by f}
\ell_M=\{f_t^*\eta\mid t\in S^1\},\qquad
\ell_V=\{(f_t|_{V_C})^*\eta_V\mid t\in S^1\}.
\end{equation}
Set $\epsilon=\PD[C]$ and assume that $\mathfrak s_\epsilon$ extends to a family $\spinc$ structure $\mathcal L_\epsilon$ on $E_f$. This holds under Assumption~\ref{assum: assumption for closed manifolds} by Lemma~\ref{lem: extension of spinc structure-Delta_f evalulation}, and also for $X\cong S^2\times S^2$ since $b_1(X)=0$. Let $\iota:V_C\hookrightarrow M$ be the inclusion. Extension by zero induces a homomorphism $\iota_*:H^2(V_C,P;\mathbb Z)\to H^2(M;\mathbb Z)$. Since $H^2(V_C,P;\mathbb{Z})\cong\mathbb{Z}$ and $\epsilon\in\Image(\iota_*)$ satisfies $\epsilon^2=-2$, $\iota_*$ is injective. Let $\tilde\epsilon$ be the unique element of $\iota_*^{-1}(\epsilon)$. Since $K_\eta=K_\omega$ and $K_\omega\cdot\epsilon=0$ by adjunction, we have
$\tilde\epsilon^2-K_{\eta_V}\cdot\tilde\epsilon=-2$.
\begin{lem}\label{lem: winding number and FSW of diff loop}
\[
\FSW_{\mathfrak{s}_\epsilon}([f],c)
=Q^{\eta}_\epsilon(\ell_M)
=(-1)^\sigma Q^{\eta_V}_{\tilde\epsilon}(\ell_V),
\]
where $c=c_0$ if $b^+(M)>1$ and $c=c^-_{[\omega]}$ if $b^+(M)=1$.
The sign depends only on the chosen homology orientations of
$M$ and $(V_C,\xi)$.
\end{lem}
\begin{proof}
First, we choose a suitable parameter family on $E_f$ in the chamber $c$ of $\Gamma^*(\mathcal{L}_\epsilon)$. Let $\{J'_z|z\in S^2\}$ be a smooth family of almost complex structures such that $J'_z$ is compatible with $\omega'_z$ for every $z$ and set $J=J_{x_0}'$.

Let $\mathfrak{p}'_\rho=\{\mathfrak{T}_\rho(\omega'_z,J'_z)|z\in S^2\}$ and extend $\chi$ to $S^2$ by zero outside $D$. By the cohomology calculation for $\gamma_s$ above, with the trivialization of $\bigcup_{z\in S^2}H^2(M_z;\mathbb{R})\cong H^2(M;\mathbb{R})\times S^2$, we have
\[
[\omega'_z]=[\omega]+\frac A2\chi(z)\epsilon,\qquad
[\omega'_z]\cdot[\omega]=[\omega]^2+\frac{A^2}{2}\chi(z)\ge [\omega]^2 >0,\quad z\in S^2.
\]
By the definition of Taubes' perturbation \eqref{equa: standard parameters} and the compactness of $S^2$, for all sufficiently large $\rho$ we have $Pr_{\mathcal L_\epsilon,\mathfrak p'_\rho}(z)\in\mathbf K_{-[\omega]}(M)$ for every $z\in S^2$. Then by Lemma~\ref{lem: standard parameter space}, 
$\mathfrak{p}'_\rho$ is contained in the desired chamber $c$ of $\Gamma^*(\mathcal{L}_{\epsilon})$, thus
$$\FSW_{\mathfrak{s}_{\epsilon}}([f],c)=\FSW(E_f/S^2,\mathcal{L}_{\epsilon};\mathfrak{p}'_\rho).$$
We use $\Pi:\mathbb D^2\to S^2$ and $\Psi_b$ chosen after
\eqref{equa: clutching family of loop of symp morphism}. On the disk family $M\times \mathbb D^2$, the pullback of $\mathfrak p'_\rho$ defines a parameter family
$$\bar{\mathfrak p}_\rho:=\{\mathfrak T_\rho(\Psi_b^*\omega'_{\Pi(b)},
(\Psi_b^{-1})_*J'_{\Pi(b)})|b\in \mathbb D^2\}.$$ 
Its boundary family is 
$$\gamma_\rho:=\{\mathfrak{T}_\rho(f_t^*\eta,(f_t^{-1})_*J)|t\in S^1\}.$$
Since $\langle[\eta],\epsilon\rangle\le 0$ and $\epsilon\ne 0$, $Q^\eta_\epsilon$ is a well-defined homomorphism from $\pi_1(\mathcal{S}_\eta,\eta)$ to $\mathbb{Z}$. For each $b\in \mathbb D^2$, we have $$[\omega'_{\Pi(b)}]=[\omega]+\frac A2\chi(\Pi(b))\epsilon\in \operatorname{span}\langle [\omega],[\eta]\rangle.$$
By \eqref{equa: basic properties of eta, omega}, we have $[\eta]\cdot\epsilon=0$. Consequently, for every $b\in D^2$,
\[
\begin{aligned}
\langle[\eta],[\omega'_{\Pi(b)}]\rangle
&=\langle[\eta],
\left([\omega]+\frac A2\chi(\Pi(b))\epsilon\right)\rangle\\
&=\langle[\eta],[\omega]\rangle
=[\omega]^2+\frac{A^2}{2}>0.
\end{aligned}
\]
Thus $\bar{\mathfrak p}_\rho$ is admissible by Lemma~\ref{lem: admissible symplectic extension}. By the choice of Taubes' perturbation near the base point $x_0\in S^2$, we have
$$Q^\eta_{\epsilon}(\ell_M)=\FSW(M,\mathfrak{s}_{\epsilon};\bar{\mathfrak{p}}_\rho)=\FSW(E_f/S^2,\mathcal{L}_{\epsilon};\mathfrak{p}'_\rho)=\FSW_{\mathfrak{s}_{\epsilon}}([f],c).$$

By the definition of $\eta$, $\eta=\omega$ on the complement of
$\mathcal{N}(C)\subset \operatorname{Int}(V_C)$. Let $U\subset V_C$ be a small collar of $P$ disjoint from $\mathcal{N}(C)$. By Lemma~\ref{lem: construction of a loop of symp morphism}, $f_t$ preserves $U$ and coincides with the normalized Reeb rotation $\rho$ \eqref{equa: circle action on partial N(C)} there. Since $\mathcal{N}(C)\subset \operatorname{int}(V_C)$, $\eta=\omega$ on $M\backslash\mathcal{N}(C)$ and $f_t\in \Symp(M,\omega)$ for each $t$, we have
\[
(f_t|_{V_C})^*\eta_V|_U
=(f_t|_U)^*\omega|_U
=\omega|_U=\eta_V|_U.
\]
Since $P\cong\mathbb{RP}^3$, the map
$H^2(V_C,P;\mathbb R)\to H^2(V_C;\mathbb R)$ is injective.
Each $f_t|_{V_C}$ is isotopic to the identity, so
$[(f_t|_{V_C})^*\eta_V-\eta_V]=0$ in $H^2(V_C,P;\mathbb R)$. Therefore $\ell_V$ is a based loop in
$\mathcal S_{\eta_V,\partial}$. Moreover, $f_t$ preserves $M\setminus\operatorname{Int}(V_C)$,
where $$f_t^*\eta=f_t^*\omega=\omega=\eta.$$
Since $\langle[\eta_V],\tilde\epsilon\rangle\le0$, $Q_{\tilde\epsilon}^{\eta_V}$
is a well-defined homomorphism from $\pi_1(\mathcal S_{\eta_V,\partial},\eta_V)$ to $\mathbb{Z}$. By the excision theorem [Proposition 3.12, \cite{MunozEchanez25}], we have the second equality.
\end{proof}
As a result, $\FSW_{\mathfrak{s}_{\epsilon}}([f],c)$ depends only on the loop $\{f_t|_{V_C}\}$, which is determined by $n$ and $h$. 

\begin{defi}\label{defi: w(h,n)}
With a specified homology orientation, we define 
\[
w(h,n):=Q_{\tilde\epsilon}^{\eta_V}(\ell_V).
\] 
\end{defi}
\subsection{Proof of the main theorem}\label{subsec: charge conjugation and calculation}
Let $(M,\omega)$ be a closed symplectic $4$-manifold satisfying Assumption \ref{assum: assumption for closed manifolds}, and let $C\subset M$ be a closed symplectic sphere of self-intersection $-2$, and set $W=\overline{M\backslash V_C}$, $\omega_W=\omega|_W$, and $Y=\partial W$. Let $X$ be the rational ruled surface in Section \ref{subsec: local calculation for hirzebruch surface} and let $\mathfrak{s}_\theta$ be the canonical $\spinc$ structure. In this section, we compute specific values of $w(h,n)$ using the model $X$. Together with the charge conjugation symmetry in family Seiberg--Witten theory, we get obstructions of existence of isotopies in $\Symp(W,\omega_W;Y)$.

With the identification
$F$ in Section \ref{subsec: local calculation for hirzebruch surface}, let $\epsilon=\PD\bigl((F_0)_*[S^-_0]\bigr)$, let $L_\epsilon$ be a line bundle with $c_1(L_\epsilon)=\epsilon$, and set
\[
\kappa=[\theta],\qquad
\mathfrak s_\epsilon=\mathfrak s_\theta\otimes L_\epsilon.
\]
By adjunction, $\epsilon^2=-2$ and $K_\theta\cdot\epsilon=0$,
so $d(\mathfrak s_\epsilon)=-2$. %

Since $b_1(X)=0$, $\mathfrak s_\epsilon$ extends over $E_f/S^2$ for every loop $f$ in $\Diff_0(X)$, and we still denote a chosen extension by
$\mathcal L_\epsilon$.
 Since $b^+(X)=1$,
we use the chamber $c^-_\kappa$, characterized by
$Pr_{\mathcal L_\epsilon,\mathfrak p}(b)\cdot\kappa<0$ for parameter families $\mathfrak p$ in this chamber.

Recall the definition of $f_X$ in Definition \ref{defi: f_X} and $h=\{h_t|t\in S^1\}$ in \eqref{equa: rotation h_t}.
\begin{lem}\label{lem: FSW of f_X}
$\FSW_{\mathfrak{s}_\epsilon}([f_X],c^-_\kappa) =\FSW_{\mathfrak{s}_\epsilon}([h],c^-_\kappa)=\pm1$. 
\end{lem}
\begin{proof}
By Corollary \ref{cor: f is homotopic to h}, $f_X$ is homotopic to $\{h_t|t\in S^1\}$ in $\Diff_0(X)$. Therefore the first equality holds, and we can identify the $S^2$ family determined by $h_t$ with $E_{f_X}$.

By reparametrizing the disk family away from $0\in\Delta$, we assume that $J_b$ is constant in the radial direction near $\partial\Delta$.
Let $\widehat\theta$ be a $J_1$-K\"ahler form representing $\kappa$. For each $t\in \partial\Delta$, $h_t:(X,J_1)\to(X,J_t)$ is biholomorphic, so
$(h_t^{-1})^*\widehat\theta$ is $J_t$-K\"ahler, and $[(h_t^{-1})^*\widehat\theta]=\kappa$ since $h_t\in \Diff_0(X)$.
By Lemma~\ref{lem: a family of symp forms on (X,S^+)}, there is a smooth family of $J_b$-K\"ahler forms in $\kappa$. On the collar where $J_{rt}=J_t$, we can glue this family and $(h_t^{-1})^*\widehat\theta$ by a radial cutoff function. By the convexity of the space of K\"ahler forms, there is a $J_b$-K\"ahler family $\omega_b$ in $\kappa$ with $\omega_{rt}=(h_t^{-1})^*\widehat\theta$ near $\partial\Delta$.\\
Set $\mathfrak{p}_\rho=(g,\mu)=\{\mathfrak{T}_\rho(\omega_b,J_b)|b\in\Delta\}$. By [Lemma 3, \cite{Smirnov2022}],
\[
\mu_t=(h_t^{-1})^*\mu_1,\qquad
g_t=(h_t^{-1})^*g_1:=g_1\circ (h_t)_*
\]
for each $t \in \partial \Delta$. With our convention of gluing $(t,x)_+\sim(t,f_t(x))_-$ in \eqref{equa: clutching family of loop of symp morphism},
$\mathfrak{p}_\rho$ and the constant parameter family $\{\mathfrak{T}_\rho(\omega_1,J_1)\}$ on $D^2_-$ descend to a family
$\bar{\mathfrak p}_\rho$ on $E_{h^{-1}}$. Since $[\omega_b]\cdot\kappa>0$ for each $b\in\Delta$, the period map of
$\bar{\mathfrak p}_\rho$ pairs negatively with
$\kappa$ when $\rho$ is sufficiently large, and $\bar{\mathfrak{p}}_\rho$ lies in the chamber
$c^-_\kappa$. Hence
\[
\FSW_{\mathfrak s_\epsilon}
([h]^{-1},c^-_\kappa)
=
\FSW(E_{h^{-1}}/S^2,
\mathcal L_\epsilon;\bar{\mathfrak p}_\rho)=\FSW(X,
\mathfrak{s}_\epsilon;\mathfrak p_\rho).
\]

By \cite{Taubes1996,Kronheimer1998,Bradlow1990}, monopoles in $\mathcal M^{\mathfrak s_\epsilon}_{\mathfrak p_\rho}:=\bigcup_{b\in\Delta}\mathcal M^{\mathfrak s_\epsilon}_{(g_b,\mu_b)}$ are identified with effective divisors in $\PD(\epsilon)$. Such a divisor does not occur on $X_b\cong\mathbb F_0$ for $b\ne0$, while its unique representative on $X_0$ is $S^-_0$. The constant family on $D^2_-$ also has fibre
$(X,J_1)\cong\mathbb F_0$, so it contributes no solutions. Thus
$\mathcal M^{\mathfrak{s}_\epsilon}_{\mathfrak p_\rho}$ consists of a unique point. By Proposition~\ref{pro: Kahler families on ruled surfaces}, we have the surjectivity of $\rho_*\circ\KS$ onto
$H^1(S^-_0,\mathcal N_{S^-_0|X_0})$. By [Theorem 2.1, \cite{FriedmanMorgan1995}],[Propositions 4.2 and 4.5, \cite{Kronheimer1998}] and [Theorem 8, \cite{Smirnov2020}],  the solution in $\mathcal{M}^{\mathfrak{s}_\epsilon}_{\mathfrak{p}_\rho}$ is regular, so $\FSW_{\mathfrak s_\epsilon}([h]^{-1},c^-_\kappa)=\mp1$.
Since $\FSW_{\mathfrak s_\epsilon}(\cdot,c^-_\kappa)$ is a homomorphism,
$\FSW_{\mathfrak s_\epsilon}([h],c^-_\kappa)
=-\FSW_{\mathfrak s_\epsilon}([h]^{-1},c^-_\kappa)=\pm1$,
which proves the lemma.
\end{proof}
Let $h_\pm^{(n)}$ be as in Definition~\ref{defi: isotopies between tau_C, tau_Y to id}. Their definitions give
$F(C,n,h_-^{(n)},h_+^{(n)})=f_X^n$.
\begin{lem}\label{lem: local calculation}
$w(h^{(n)}_-,n)=\pm n\in\mathbb Z$.
\end{lem}
\begin{proof}
Recall that $\tilde\theta$ is the symplectic form on $X$ which coincides with $\theta$ near $U^+$ and satisfies
$\langle[\tilde\theta],[S^-]\rangle\leq 0$.
Applying Lemma~\ref{lem: winding number and FSW of diff loop}
to the loop $f_X=\{f_t|t\in S^1\}$ and these two symplectic forms, we obtain that
\[
\FSW_{\mathfrak{s}_\epsilon}([f_X],c^-_\kappa)
=
\pm Q_{\tilde\epsilon}^{\tilde\theta|_V}
(\ell_V).
\]
Here, $\ell_V:=\{(f_{t}|_V)^*(\tilde\theta|_V)|t\in S^1\}$. By Lemma~\ref{lem: FSW of f_X}, the left-hand
side is equal to $\pm1$. Since $Q_{\tilde\epsilon}^{\tilde\theta|_V}$ is a homomorphism, for each $n\in \mathbb{Z}$, $w(h_-^{(n)},n)=n\,w(h_-^{(1)},1)=\pm n$.

\end{proof}

\begin{proof}[Proof of Theorem \ref{introthm: symp mapping class and large curve}]
Return to $(M,\omega)$ and set $\epsilon=\PD[C]$, $K=K_\omega$, and $\mathfrak s_\epsilon=\mathfrak s_\omega\otimes L_\epsilon$, where $c_1(L_\epsilon)=\epsilon$.
Suppose that $\tau_Y^n$ is isotopic to $id$ in $\Symp(W,\omega_W;Y)$, and let $H$ be an isotopy from $id$ to $\tau_Y^n$ in it. By Lemma~\ref{lem: common collar for relative isotopies}, we may take $H$ relative to a common collar of $Y$.

Using the identification $j:V_C\cong V$, we transport the isotopy $h_-^{(n)}$ to an isotopy on $V_C$. With the identification, $f:=F(C,n,h_-^{(n)},H)$ is a based loop in $\Symp(M,\omega)$. By
Lemma~\ref{lem: extension of spinc structure-Delta_f evalulation}, there is an extension $\mathcal L_\epsilon$ of $\mathfrak{s}_\epsilon$ on $E_f$. By Lemmas
\ref{lem: winding number and FSW of diff loop} and
\ref{lem: local calculation},
$\FSW_{\mathfrak{s}_\epsilon}([f])=\pm n\in \mathbb{Z}$. 

Since $f_t^*\omega=\omega$, the constant forms on the $D^2_\pm$ define a fiberwise symplectic family $\{\omega_z|z\in S^2\}$ on $E_f/S^2$, with constant cohomology class $[\omega]$.
Let $\mathfrak{p}_\rho=(g,\mu)=\{\mathfrak{T}_\rho(\omega_z,J_z)|z\in S^2\}$ be a parameter family determined by a corresponding almost K\"ahler family, and set $\bar{\mathfrak{p}}_\rho=(g,-\mu)$. With the fixed homology orientation specified by the symplectic structure, 
$$\FSW_{\mathfrak{s}_\epsilon}([f])=\FSW(E_f/S^2,\mathcal{L}_\epsilon;\mathfrak{p}_\rho)=(-1)^{1+\frac{K^2-\sigma(M)}{8}}\FSW(E_f/S^2,\overline{\mathcal{L}_\epsilon};\bar{\mathfrak{p}}_\rho)$$
by charge conjugation with the fixed homology orientation, as in [proof of Lemma~3.6, \cite{MunozEchanez25}]. Since $Pr_{\overline{\mathcal L_\epsilon},\bar{\mathfrak p}_\rho}=-Pr_{\mathcal L_\epsilon,\mathfrak p_\rho}$ and $b^+(M)>1$, the conjugate parameter family also lies in the canonical chamber. Hence
$$\FSW_{\mathfrak{s}_{K-\epsilon}}([f])=\FSW(E_f/S^2,\overline{\mathcal{L}_\epsilon};\bar{\mathfrak{p}}_\rho)=(-1)^{1+\frac{K^2-\sigma(M)}{8}}\FSW_{\mathfrak{s}_\epsilon}([f])=\pm n.$$
Since $\epsilon^2=-2\ne 0=\langle K,\epsilon\rangle$, $K-\epsilon \ne 0$. Then by [Theorem 1.3, \cite{Taubes1996}] and $$[\omega]\cdot(K_\omega-\epsilon)
=[\omega]\cdot K_\omega-\int_C\omega\le0,$$
the moduli space $\mathcal{M}^{\overline{\mathcal{L}_\epsilon}}_{\mathfrak{p}_\rho}$ is empty when $\rho$ is sufficiently large. Since $\mathfrak p_\rho$ is the Taubes parameter family, $Pr_{\overline{\mathcal L_\epsilon},\mathfrak p_\rho}(S^2) \subset \mathbf{K}_{-[\omega]}$ when $\rho$ is large enough. By Lemma~\ref{lem: standard parameter space}, $\mathfrak p_\rho$ lies in the same canonical chamber as $\bar{\mathfrak p}_\rho$, so $\FSW_{\mathfrak{s}_{K-\epsilon}}([f])=\#\mathcal{M}^{\overline{\mathcal{L}_\epsilon}}_{\mathfrak{p}_\rho}=0$. As a result, $n$ must be equal to $0$, and the order of 
$$[\tau_Y]\in \pi_0(\Symp(W,\omega_W;Y))$$ 
is infinite. By Lemma~\ref{lem: smooth trivial Dehn twist for -2 sphere},
$[\tau_Y^2]$ belongs to $K(W,\omega_W;Y)$ and has infinite order in this group.

\end{proof}

\subsection{Large symplectic surfaces from $\mathbb{CP}^2\#9\overline{\mathbb{CP}^2}$}\label{subsec: large symp curves from E(1)}
The purpose of this section is to construct examples of symplectic spheres with ``large'' area. Let $X=\mathbb {CP}^{2}\#9\,\overline{\mathbb {CP}}^{2}$, and fix a standard basis
\[
 H,e_1,\ldots,e_9\in H_2(X;\mathbb Z),
 \qquad
 H^2=1,\qquad e_i^2=-1, \quad \langle H,e_i\rangle=0, \quad i=1,...,9.
\]
\begin{lem}\label{lem: complex model of large -2 sphere}
There exist a complex structure $J$ on $X$, disjoint embedded
$J$-holomorphic curves $S$ and $F$ such that
\[
 [S]=H-e_1-e_2-e_3,
 \qquad
 [F]=3H-e_1-\cdots-e_9.
\]
Moreover, $S$ is the unique irreducible curve of self-intersection $\le -2$.
\end{lem}
\begin{proof}
Choose a smooth cubic curve $T\subset\mathbb{CP}^2$ and a line
$L\subset\mathbb{CP}^2$ intersecting $T$ transversely at different points $p_1,p_2,p_3$.
Choose six different points $p_4,\ldots,p_9\in T\setminus\{p_1,p_2,p_3\}$ and let
\[
\pi:X=\operatorname{Bl}_{p_1,\ldots,p_9}\mathbb{CP}^2\rightarrow\mathbb{CP}^2
\]
be the corresponding blow-up map. Let $S$ and $F$ be the proper transforms of $L$ and $T$, respectively. Then $[S]=H-e_1-e_2-e_3 $ and $[F]=3H-\sum_{i=1}^9e_i$.
Since $L\cap T=\{p_1,p_2,p_3\}$,
their proper transforms $S$ and $F$ are disjoint. Moreover,
\[
S^2=-2,\qquad F^2=0,\qquad \langle S, F\rangle=0 ,
\]
and the canonical class of $X$ is $K_X =-\PD([F])$.

Let $R$ be an irreducible curve in $X$ with $R^2\le -2$. Since $F^2=0$, we have $R\ne F$. The intersection positivity implies that $\langle F, R\rangle \geq0$, and hence 
\[
2p_a(R)-2
=
R^2+\langle K_X, R\rangle
\le
-2-\langle F, R\rangle\le -2 
\]
by the adjunction formula. Since $p_a(R)\ge 0$, we have
\[R^2=-2,\qquad
p_a(R)=0,\qquad \langle F, R\rangle=0 .
\]
Write $[R]=dH-\sum_{i=1}^9m_ie_i$. Then
\begin{equation}\label{equa: root equations}
3d=\sum_{i=1}^9m_i,
\qquad
d^2-\sum_{i=1}^9m_i^2=-2 .
\end{equation}
Since $R$ is distinct from every exceptional divisor, each of which is irreducible, intersection positivity gives $m_i\geq0$ for every $i$. If $d=0$, then $\sum_{i=1}^9m_i^2=2$ implies that $(m_i,m_j)=(1,1)$ for some $i\ne j\in \{1,...,9\}$ and $m_k=0$ for any $k\ne i,j$. This is impossible since $\sum_{i=1}^9m_i=0$ in the case. As a result, $d$ must be a positive number, and $R$ is not an exceptional divisor. 

Let
$\overline R=\pi(R)\subset\mathbb{CP}^2$. Then $R$ is the proper transform of $\overline R$, and
\[
m_i=\operatorname{mult}_{p_i}(\overline R)\geq 0.
\]
Since $\overline R\neq T$ and $T$ is smooth at each $p_i$,
the local intersection multiplicity satisfies
\[
I_{p_i}(\overline R,T)\geq m_i.
\]
By B\'ezout's theorem and the first equation in
\eqref{equa: root equations},
\[
3d=\overline R\cdot T
=\sum_{q\in\overline R\cap T}I_q(\overline R,T)
\geq\sum_{i=1}^9m_i=3d,
\]
so equality holds throughout. In particular,
$\overline R\cap T\subset\{p_1,\ldots,p_9\}$ and
$I_{p_i}(\overline R,T)=m_i$ for every $i$. Hence, $\overline R|_T=\sum_{i=1}^9m_ip_i$ as a divisor on $T$.
Consequently,
\begin{equation}\label{equa: restriction to elliptic curve}
\mathcal O_T(d)
\cong
\mathcal O_T\left(\sum_{i=1}^9m_ip_i\right).
\end{equation}
For a fixed integer solution of \eqref{equa: root equations}, if
$m_j>0$ for some $j\geq4$, equation
\eqref{equa: restriction to elliptic curve} defines a proper closed subset of the parameter space of $(p_4,\ldots,p_9)\in T^6$. Since there are only countably many such integer solutions, we may choose $(p_4,\ldots,p_9)$ outside the union of these subsets.\\
With this choice of $(p_4,\ldots,p_9)$, it remains to consider an irreducible curve $R$ with $m_4=\cdots=m_9=0$. By the Cauchy–Schwarz inequality and \eqref{equa: root equations},
\[
9d^2=(m_1+m_2+m_3)^2
\leq
3(m_1^2+m_2^2+m_3^2)
=
3(d^2+2).
\]
Since $d$ is a positive integer, we obtain $d=1$. Equality in the Cauchy–Schwarz inequality then implies that $m_1=m_2=m_3=1$.
As a result,
\[
[R]=H-e_1-e_2-e_3=[S].
\]
By the intersection positivity, $S$ is the unique irreducible $(-2)$-curve in $X$.
\end{proof}
\begin{lem}\label{lem: large rational surface in E(1)}
There is a sequence of K\"ahler forms $\{\eta_{n}|n\geq 2\}$ on $(X,J)$ in Lemma \ref{lem: complex model of large -2 sphere} such that
\begin{equation}\label{equa: ratio of area of F and S}
 \frac{\int_F\eta_{n}}{\int_S\eta_{n}}
 \longrightarrow 0.
\end{equation}
\end{lem}
\begin{proof}
Now define the following cohomology classes.  Put
\[
\varepsilon_n=\frac1n,
\qquad
t_n=1+\frac{1}{4\varepsilon_n},
\qquad
x_n=t_n+\varepsilon_n ,
\]
and define
\begin{equation}\label{equa: Kahler class sequence}
\kappa_n
=
x_n\PD[F]
+
\varepsilon_n\PD[e_9]
-
\frac12\PD[S].
\end{equation}
Using
\[
F^2=0,\qquad e_9^2=-1,\qquad \langle F, e_9\rangle=1,
\qquad
\langle S, F\rangle=\langle S, e_9\rangle=0,
\qquad
S^2=-2 ,
\]
we obtain
\begin{equation}\label{equa: area of F and S}
\langle \kappa_n, F \rangle=\varepsilon_n ,\quad 
\langle \kappa_n, S \rangle=1,
\end{equation}
\begin{equation}\label{equa: square of Kahler class}
\kappa_n^2
=
2x_n\varepsilon_n-\varepsilon_n^2-\frac12
=
2\varepsilon_n+\varepsilon_n^2>0 .
\end{equation}
We now show that $\kappa_n$ pairs positively with every irreducible curve on $X$. We begin with an irreducible $(-1)$-curve $E$ on $X$. By the adjunction formula and $K_X=-\PD[F]$,
$$2p_a(E)-2=-1-F\cdot E\le-1,$$
Thus $p_a(E)=0$ and $\langle F, E\rangle=1$. In other words, $E$ is an exceptional curve. Consider the lattice
\[
\Lambda
=
\{r\in H_2(X;\mathbb Z)\mid \langle r, F\rangle=\langle r, e_9\rangle=0\}.
\]
Due to the signature of $H^2(X;\mathbb{Z})$, $\Lambda$ is negative definite. Set
\[
c=1+\langle E, e_9\rangle,
\qquad
r=E-e_9-cF .
\]
Then $r\in\Lambda$ since $\langle r,F\rangle=\langle r, e_9\rangle=0$. We can see that 
$$r^2=-1-2\langle E,e_9\rangle-2c\langle E,F\rangle-1+2c\langle e_9,F\rangle-c^2\cdot0=-2c.$$
Thus we have $E=e_9+r-\frac{r^2}{2}F$ and
\[
 \langle F,E\rangle=1, \quad \langle e_9,E\rangle=c-1,\quad \langle S,E\rangle = \langle S,r\rangle.
\]
Since
\[
(u,v):=-\langle u, v\rangle
\]
is a positive definite inner product on $\Lambda\otimes_{\mathbb Z}\mathbb R$, let $\|\cdot\|$ denote the corresponding norm. Then
\begin{align}\label{equa: positivity on exceptional divisors}
\langle \kappa_n, E\rangle &= x_n+\varepsilon_n(c-1)-\frac{1}{2}\langle S,r\rangle=t_n+
\frac{\varepsilon_n}{2}\|r\|^2
+\frac12(S,r)  \notag
=
t_n-\frac1{4\varepsilon_n}
+
\frac{\varepsilon_n}{2}
\left\|
r+\frac{S}{2\varepsilon_n}
\right\|^2 \nonumber \\
&=
1+
\frac{\varepsilon_n}{2}
\left\|
r+\frac{S}{2\varepsilon_n}
\right\|^2
\geq1 .
\end{align}
Therefore $\kappa_n$ pairs positively with every exceptional curve.\\
By Lemma \ref{lem: complex model of large -2 sphere}, $S$ is the unique irreducible curve in $X$ with self-intersection less than or equal to $-2$.\\ 
It remains to consider an irreducible curve $C$ with $C^2\geq0$. Since $\kappa_n^2>0$ and
\[
\kappa_n\cdot H=3x_n-\frac12>0,
\]
the class $\kappa_n$ lies in the positive-cone component containing
$H$. By our choice of $p_1,...,p_9$, $\langle H,C\rangle>0$ since $C$ is not an
exceptional curve. Hence $C$ lies in the closure of the positive cone component containing
$H$. The light cone lemma therefore gives $\langle \kappa_n, C \rangle>0$.

By [Corollary~0.2, \cite{DemaillyPaun2004}], since $X$ is projective and
\begin{equation}
 \kappa_n^2>0,  \quad \langle \kappa_n,C\rangle>0 \text{ for any irreducible curve }C\subset X,
\end{equation}
$\kappa_n$ is a K\"ahler class. Let $\eta_{n}$ be a K\"ahler form representing $\kappa_n$.
Since $S$ and $F$ are fixed holomorphic curves, they are disjoint
$\eta_{n}$-symplectic submanifolds. The conclusion follows from \eqref{equa: area of F and S}.
\end{proof}
\begin{proof}[Proof of Corollary \ref{introthm: E(1) decomposition and rational fibered Dehn twist}]
Let $F\subset E(1)$ be a regular elliptic fiber and $T\subset M_1$ be an embedded symplectic torus of self-intersection $0$. We take $\mathcal{N}(F)$ and $\mathcal{N}(T)$ to be tubular neighborhoods of $F$ and $T$, respectively. Let $\phi: \partial\mathcal{N}(F)\rightarrow\partial\mathcal{N}(T)$ be the orientation-reversing diffeomorphism in the given symplectic sum. Then $M=E(1)\backslash\mathcal{N}(F)\bigcup_\phi M_1\backslash\mathcal{N}(T)$, and $\omega$ is obtained by the symplectic sum $(E(1),\eta)\#_{F=T}(M_1,\Omega_1)$. We set 
\[
a:=\langle[\Omega_1],[T]\rangle>0,
\qquad
K_1:=K_{\Omega_1},
\qquad
C_1:=
\frac{\langle[\Omega_1],K_1\rangle}{a}+1.
\]

Let $F_X\subset X$ be the proper transform of the smooth cubic in Lemma \ref{lem: complex model of large -2 sphere}. By moving the nine distinct ordered points in the configuration space $\Conf_9(\mathbb{CP}^2)$, we obtain a diffeomorphism of pairs
\[
\Phi:(X,F_X)\xrightarrow{\cong}(E(1),F).
\]
We use $\Phi$ to transport the forms and the sphere $S$ from the preceding lemmas to $E(1)$. If $C_1\leq0$, choose any form $\eta_V$ from
Lemma~\ref{lem: large rational surface in E(1)}.
If $C_1>0$, by Lemma \ref{lem: complex model of large -2 sphere} and Lemma \ref{lem: large rational surface in E(1)},
we take a symplectic form $\eta_V$ on $E(1)$ such that the fiber $F$
and a symplectic sphere $S$ representing $H-e_1-e_2-e_3$ 
are disjoint and
\[
\frac{\langle[\eta_V],[F]\rangle}
{\langle[\eta_V],[S]\rangle}
<\frac{1}{C_1} .
\]

Set $\lambda
:=
\frac{a}{\langle[\eta_V],[F]\rangle}$ and use the rescaled form $\lambda\eta_V$. Then
\[
\langle[\lambda\eta_V],[F]\rangle
=
\langle[\Omega_1],[T]\rangle
=
a.
\]
Since $F$ and $T$ have the same symplectic area, Moser's theorem gives
an area-preserving identification $F\to T$. Keeping the normal framings
of the original sum, the resulting fibre sum is diffeomorphic to $M$
by \cite{Smith2000}. Set 
$$(M,\omega'):=(E(1),\lambda\eta_V)\#_{F=T}(M_1,\Omega_1).$$
By the canonical class formula for symplectic sums [Proposition~2.2, \cite{Smith2000}] and $K_{E(1)}=-\PD[F]$,
\begin{align*}
\langle[\omega'],K_{\omega'}\rangle
&=
\langle[\lambda\eta_V],K_{E(1)}\rangle
+
\langle[\Omega_1],K_1\rangle
+
2a
\\
&=
-a+\langle[\Omega_1],K_1\rangle+2a
\\
&=
C_1a.
\end{align*}
The sphere $S$ is disjoint from the
gluing torus and hence survives the symplectic sum. We also denote its image in $(M,\omega')$ by $S$. When $C_1\le 0$, we have
$$\langle[\omega'],K_{\omega'}\rangle\le0<\langle[\omega'],[S]\rangle,$$
thus $S$ satisfies \eqref{equa: area condition for curve}. When $C_1>0$,
\begin{align*}
\langle[\omega'],[S]\rangle
=
\lambda\langle[\eta_V],[S]\rangle
=
a
\frac{\langle[\eta_V],[S]\rangle}
     {\langle[\eta_V],[F]\rangle}
>
C_1a
=
\langle[\omega'],K_{\omega'}\rangle.
\end{align*}
Thus $S\subset (M,\omega')$ satisfies \eqref{equa: area condition for curve}. Let $V_S$ be a tubular neighborhood of $S$,
$P=\partial V_S$ and $W=\overline{M\backslash V_S}$. Set $\omega_W:=\omega'|_W$. Then $\tau_P^2$ has infinite order in
$K(W,\omega_W;P)$ by
Theorem~\ref{introthm: symp mapping class and large curve}.
\end{proof}

\printbibliography

@article{ArabadjiBaykur2025,
  title={Nielsen realization in dimension four and projective twists},
  author={Arabadji, Mihail and Baykur, R Inanc},
  journal={Advances in Mathematics},
  volume={463},
  pages={110112},
  year={2025},
  publisher={Elsevier}
}

@article{BoothbyWang,
  author  = {Boothby, William M. and Wang, Hsien-Chung},
  title   = {On contact manifolds},
  journal = {Ann. of Math. (2)},
  volume  = {68},
  year    = {1958},
  pages   = {721--734},
}

@article{Bradlow1990,
  title={Vortices in holomorphic line bundles over closed K{\"a}hler manifolds},
  author={Bradlow, Steven B},
  journal={Communications in mathematical physics},
  volume={135},
  pages={1--17},
  year={1990},
  publisher={Springer}
}

@article{DemaillyPaun2004,
  title={Numerical characterization of the K{\"a}hler cone of a compact K{\"a}hler manifold},
  author={Demailly, Jean-Pierre and Paun, Mihai},
  journal={Annals of mathematics},
  pages={1247--1274},
  year={2004},
  publisher={JSTOR}
}

@article{DuLi2026I,
  title={Elliptic twists and Dehn twists on the one point K\"ahler blowup of the K3 surface},
  author={Du, Yi and Li, Tian-Jun },
  note={https://yi-du99.github.io/papers/elliptic-twists-and-dehn-twists.pdf}
}

@article{DuLi2026II,
  title={Elliptic fibered Dehn twist on symplectic $4-$manifolds},
  author={Du, Yi and Li, Tian-Jun },
  note={https://yi-du99.github.io/papers/elliptic-fibered-dehn-twists.pdf}
}

@article{Evans2011,
  title={Symplectic mapping class groups of some Stein and rational surfaces},
  author={Evans, Jonathan David},
  year={2011}
}

@article{FriedmanMorgan1995,
  title={Obstruction bundles, semiregularity, and Seiberg-Witten invariants},
  author={Friedman, Robert and Morgan, John W},
  journal={arXiv preprint alg-geom/9509007},
  year={1995}
}

@book{Geiges,
  author    = {Geiges, Hansj{\"o}rg},
  title     = {An Introduction to Contact Topology},
  series    = {Cambridge Studies in Advanced Mathematics},
  volume    = {109},
  publisher = {Cambridge University Press},
  year      = {2008},
}

@article{Gottlieb1969,
  title={Evaluation subgroups of homotopy groups},
  author={Gottlieb, Daniel Henry},
  journal={American Journal of Mathematics},
  volume={91},
  number={3},
  pages={729--756},
  year={1969},
  publisher={JSTOR}
}

@article{GrabowskaGrabowski2025,
  title={The regularity and products in contact geometry},
  author={Grabowska, Katarzyna and Grabowski, Janusz},
  journal={Annali di Matematica Pura ed Applicata (1923-)},
  volume={205},
  number={2},
  pages={993--1015},
  year={2026},
  publisher={Springer}
}

@inproceedings{KangParkTaniguchi2024,
  title={Exotic Dehn twists and homotopy coherent group actions},
  author={Sungkyung Kang and JungHwan Park and Masaki Taniguchi},
  year={2024},
  url={ arXiv:2409.11806v2 }
}

@article{KodairaSpencer1960,
  author  = {Kodaira, Kunihiko and Spencer, D. C.},
  title   = {On deformations of complex analytic structures, III. Stability theorems for complex structures},
  journal = {Annals of Mathematics},
  volume  = {71},
  number  = {1},
  pages   = {43--76},
  year    = {1960}
}

@article{KonnoLinMukherjeeMunoz-Echaniz2024,
  title={On four-dimensional Dehn twists and Milnor fibrations},
  author={Konno, Hokuto and Lin, Jianfeng and Mukherjee, Anubhav and Mu{\~n}oz-Ech{\'a}niz, Juan},
  year={2024},
  journal={ arXiv:2409.11961v1}
}

@article{KonnoLinMukherjeeMunoz-Echaniz2024II,
  title={The monodromy diffeomorphism of weighted singularities and Seiberg--Witten theory},
  author={Hokuto Konno and Jianfeng Lin and Anubhav Mukherjee and Juan Munoz-Ech'aniz},
  year={2024},
  url={arXiv:2411.12202v1}
}

@article{Kronheimer1998,
  title={Some non-trivial families of symplectic structures},
  author={Kronheimer, Peter},
  journal={preprint},
  year={1998},
  publisher={Citeseer}
}

@article{KronheimerMrowka1997,
  title={Monopoles and contact structures},
  author={Kronheimer, Peter B and Mrowka, Tomasz S},
  journal={Inventiones mathematicae},
  volume={130},
  number={2},
  pages={209--256},
  year={1997},
  publisher={Berlin, Springer-Verlag.}
}

@article{Lerman1995,
  author  = {Lerman, Eugene},
  title   = {Symplectic cuts},
  journal = {Mathematical Research Letters},
  volume  = {2},
  number  = {3},
  pages   = {247--258},
  year    = {1995},
  doi     = {10.4310/MRL.1995.v2.n3.a2}
}

@article{LiLiu2001,
  title={Family Seiberg-Witten invariants and wall crossing formulas},
  author={Li, Tian-Jun and Liu, Ai-Ko},
  journal={arXiv preprint math/0107211},
  year={2001}
}

@article{LiZhang2007,
  title={Comparing tamed and compatible symplectic cones and cohomological properties of almost complex manifolds},
  author={Li, Tian-Jun and Zhang, Weiyi},
  journal={arXiv preprint arXiv:0708.2520},
  year={2007}
  }

@article{Lin2022,
  title={The family Seiberg-Witten invariant and nonsymplectic loops of diffeomorphisms},
  author={Lin, Jianfeng},
  journal={arXiv preprint arXiv:2208.12082},
  year={2022}
}

@article{LiUsher2006,
  title={Symplectic forms and surfaces of negative square},
  author={Li, Tian-Jun and Usher, Michael},
  year={2006}
}

@article{Miyazawa2024,
  title={Boundary Dehn twists on Milnor fibers and Family Bauer--Furuta invariants},
  author={Miyazawa, Jin},
  journal={arXiv preprint arXiv:2410.21742},
  year={2024}
}

@article{MunozEchanez25,
  title={Configurations of Lagrangian spheres in $ K3 $ surfaces},
  author={Mu{\~n}oz-Ech{\'a}niz, Juan},
  journal={arXiv preprint arXiv:2507.15039},
  year={2025}
}

@article{OrneaVerbitsky2007,
  author       = {Ornea, Liviu and Verbitsky, Misha},
  title        = {Embeddings of compact Sasakian manifolds},
  journal      = {Mathematical Research Letters},
  volume       = {14},
  number       = {4},
  pages        = {703--710},
  year         = {2007},
  doi          = {10.4310/MRL.2007.v14.n4.a15},
  eprint       = {math/0609617},
  archivePrefix= {arXiv}
}

@phdthesis{Seidel1997,
  title={Floer homology and the symplectic isotopy problem},
  author={Seidel, Paul},
  year={1997},
  school={University of Oxford}
}

@article{Seidel2003,
  title={Lectures on four-dimensional Dehn twists},
  author={Seidel, Paul},
  journal={arXiv preprint math/0309012},
  year={2003}
}

@article{Smirnov2020,
  title={From flops to diffeomorphism groups},
  author={Smirnov, Gleb},
  journal={Geometry \& Topology},
  volume={26},
  number={2},
  pages={875--898},
  year={2022},
  publisher={MSP Berkeley, CA, USA}
}

@article{Smirnov2022,
  title={Symplectic mapping class groups of K3 surfaces and Seiberg--Witten invariants},
  author={Smirnov, Gleb},
  journal={Geometric and Functional Analysis},
  volume={32},
  number={2},
  pages={280--301},
  year={2022},
  publisher={Springer}
}

@article{Smirnov2023,
  title={Symplectic mapping class groups of blowups of tori},
  author={Smirnov, Gleb},
  journal={Journal of Topology},
  volume={16},
  number={3},
  pages={877--898},
  year={2023},
  publisher={Wiley Online Library}
}

@article{Taubes1994,
  title={The Seiberg-Witten invariants and symplectic forms},
  author={Taubes, Clifford Henry},
  journal={Mathematical Research Letters},
  volume={1},
  number={6},
  pages={809--822},
  year={1994},
  publisher={International Press of Boston}
}

@article{Taubes1995,
  title={More constraints on symplectic forms from Seiberg-Witten invariants},
  author={Taubes, Clifford Henry},
  journal={Mathematical Research Letters},
  volume={2},
  number={1},
  pages={9--13},
  year={1995},
  publisher={Citeseer}
}

@article{Taubes1996, title={SW $\Rightarrow$ Gr: from the Seiberg-Witten equations to pseudo-holomorphic curves}, author={Taubes, Clifford H}, journal={Journal of the American Mathematical Society}, pages={845--918}, year={1996}, publisher={JSTOR} }

@article{Uljarevic2014,
  title={Floer homology of automorphisms of Liouville domains},
  author={Uljarevic, Igor},
  journal={arXiv preprint arXiv:1404.2128},
  year={2014}
}

@article{Usher2006,
  title={Minimality and symplectic sums},
  author={Michael Usher},
  journal={International Mathematics Research Notices},
  year={2006},
  volume={2006},
  pages={49857}
}

@article{Wendl2013,
  title={Non-exact symplectic cobordisms between contact 3-manifolds},
  author={Wendl, Chris},
  journal={Journal of Differential Geometry},
  volume={95},
  number={1},
  pages={121--182},
  year={2013},
  publisher={Lehigh University}
}

@article{Manetti2004,
  title = {Lectures on deformations of complex manifolds},
  author = {Manetti, Marco and others},
  journal = {Rend. Mat. Appl.(7)},
  volume = {24},
  pages = {1--183},
  year = {2004},
}

@article{ChiangDingKoert12,
  title = {Open books for Boothby-Wang bundles, fibered Dehn twists and the mean Euler characteristic},
  author = {River Chiang and Fan Ding and Otto van Koert},
  journal = {Journal of Symplectic Geometry},
  year = {2012},
  volume = {12},
  pages = {379-426},
}

@article{Drobnjak2026,
  title = {Exotic symplectomorphisms of strong fillings},
  author = {Drobnjak, Du{\v{s}}an},
  journal = {arXiv preprint arXiv:2610.22782},
  year = {2026},
}

@article{BamlerKleiner2019,
  title = {Ricci flow and contractibility of spaces of metrics},
  author = {Bamler, Richard H and Kleiner, Bruce},
  journal = {arXiv preprint arXiv:1909.08710},
  year = {2019},
}

@article{KronheimerMrowka2021,
  title = {The Dehn twist on a sum of two K3 surfaces},
  author = {Kronheimer, Peter B and Mrowka, Tomasz S},
  journal = {Mathematical Research Letters},
  volume = {27},
  number = {6},
  pages = {1767--1783},
  year = {2021},
  publisher = {International Press of Boston, Inc. Somerville, MA 02143, USA},
}

@article{KrannichKupers2025,
  title = {On Torelli groups and Dehn twists of smooth 4-manifolds},
  author = {Krannich, Manuel and Kupers, Alexander},
  journal = {Bulletin of the London Mathematical Society},
  volume = {57},
  number = {3},
  pages = {956--963},
  year = {2025},
  publisher = {Wiley Online Library},
}

@article{Lin2023,
  title = {Isotopy of the Dehn twist on K3\# K3 after a single stabilization},
  author = {Lin, Jianfeng},
  journal = {Geometry \& Topology},
  volume = {27},
  number = {5},
  pages = {1987--2012},
  year = {2023},
  publisher = {Mathematical Sciences Publishers},
}

@article{HackingKeating2021,
  title = {Symplectomorphisms of some Weinstein 4-manifolds},
  author = {Hacking, Paul and Keating, Ailsa},
  journal = {arXiv preprint arXiv:2112.06797},
  year = {2021},
}

@article{McduffSymington1996,
  title = {Associativity properties of the symplectic sum},
  author = {McDuff, Dusa and Symington, Margaret},
  journal = {Mathematical Research Letters},
  volume = {3},
  number = {5},
  pages = {591--608},
  year = {1996},
  publisher = {International Press of Boston, Inc. Somerville, MA 02143, USA},
}

@article{Banyaga2010,
  title = {Introduction to the Group of Symplectomorphisms},
  author = {Banyaga, Augustin},
  year = {2010},
  journal = {African Diaspora Journal of Mathematics},
  volume = {9},
  number = {2},
  pages = {120--138},
}

@phdthesis{Doerner2014,
  author = {D{\"o}rner, Max Robert},
  title = {The Space of Contact Forms Adapted to an Open Book},
  school = {Universit{\"a}t zu K{\"o}ln},
  year = {2014},
  url = {https://kups.ub.uni-koeln.de/5567/1/Dissertation_Max_Doerner.pdf},
}

@article{Smith2000,
  title = {On moduli spaces of symplectic forms},
  author = {Smith, Ivan},
  journal = {Mathematical Research Letters},
  volume = {7},
  number = {6},
  pages = {779--788},
  year = {2000},
  publisher = {International Press of Boston, Inc. Somerville, MA 02143, USA},
}

@article{WehrheimWoodward2016,
  title = {Exact triangle for fibered Dehn twists},
  author = {Wehrheim, Katrin and Woodward, Chris T},
  journal = {Research in the Mathematical Sciences},
  volume = {3},
  number = {1},
  pages = {17},
  year = {2016},
  publisher = {Springer},
}

@article{SmithWemyss2020,
  title = {Double bubble plumbings and two-curve flops},
  author = {Ivan Smith and Michael Wemyss},
  journal = {Selecta Mathematica},
  year = {2020},
  volume = {29},
  pages = {1-62},
}

@article{KonnoMallickTaniguchi2023,
  title = {Exotic Dehn twists on 4-manifolds},
  author = {Hokuto Konno and Abhishek Mallick and Masaki Taniguchi},
  journal = {Geometry \& Topology},
  year = {2023},
}

@misc{Konno2026Exotic,
  author = {Hokuto Konno},
  title = {Exotic {Dehn} twists on sums of 4-manifolds, nuclei, and exotic structures},
  year = {2026},
  url = {https://arxiv.org/abs/2611.04541},
}

\end{document}